\documentclass[12pt,reqno]{amsart}
\usepackage[T1]{fontenc}
\usepackage{lmodern}
\usepackage{amssymb,mathtools,microtype,enumitem}
\usepackage[a4paper,hmargin=29mm,vmargin=25mm]{geometry}
\usepackage{booktabs}
\usepackage{placeins}
\usepackage{tikz}
\usetikzlibrary{calc}
\usepackage[hidelinks]{hyperref}
\hypersetup{
  pdftitle={Illumination of three-dimensional bodies of constant width by four directions},
  pdfauthor={Longzhen Zhang and Senlin Wu},
  pdfkeywords={Illumination number, convex body of constant width, circumradius, contact points, homothetic covering}
}

\newtheorem{theorem}{Theorem}[section]
\newtheorem{lemma}[theorem]{Lemma}
\newtheorem{proposition}[theorem]{Proposition}
\newtheorem{corollary}[theorem]{Corollary}
\theoremstyle{remark}

\numberwithin{equation}{section}

\newcommand{\R}{\mathbb{R}}
\newcommand{\Sph}{\mathbb{S}}
\newcommand{\ip}[2]{\left\langle #1,#2\right\rangle}
\newcommand{\norm}[1]{\left\| #1\right\|}
\DeclareMathOperator{\conv}{conv}
\DeclareMathOperator{\diam}{diam}
\DeclareMathOperator{\intr}{int}
\DeclareMathOperator{\pos}{pos}
\DeclareMathOperator{\relint}{relint}

\DeclareMathOperator{\aff}{aff}
\DeclareMathOperator{\lin}{lin}

\begin{document}

\title[Illumination of bodies of constant width in $\R^3$] {Illumination of
  three-dimensional bodies of constant width by four directions}

\author{Longzhen Zhang} \address{Center for Applied Mathematics, Tianjin
  University, Tianjin, 300072, China} \email{zhanglongzhen@tju.edu.cn}
\thanks{Corresponding author: Longzhen Zhang.}

\author{Senlin Wu} \address{School of Mathematics, North University of China,
  Taiyuan, 030051, China} \email{wusenlin@nuc.edu.cn}



\begin{abstract}
  We prove that the illumination number of every convex body of constant width
  in $\R^3$ is four. In particular, every such body can be covered by four
  smaller positive homothetic copies of itself. More generally, consider a
  family of convex bodies of the same constant width in $\R^3$ with a common
  smallest enclosing ball. If the convex hull of their common contact points
  contains the center of the ball, then four directions chosen using at most
  four of these points illuminate every member of the family. The convexity
  of squared distances to rays and an estimate involving the endpoints of a
  diameter reduce the proof to finitely many explicit arithmetic comparisons.
\end{abstract}

\maketitle

\section{Introduction}
\label{sec:intro}

Let $\ip{\cdot}{\cdot}$ and $\norm{\cdot}$ be the \emph{inner product} and the
\emph{norm} of the Euclidean space $\R^d$. We write $o$ for the origin and
$\Sph^{d-1}=\left\{v\in\R^d\;\middle\vert\;\norm{v}=1\right\}$. For a positive
integer $m$, put $[m]=\{1,\ldots,m\}$. A \emph{convex body} in $\R^d$ is a
compact convex set with nonempty interior. For a convex body $K$, a vector $v\ne
o$ \emph{illuminates} $x\in\partial K$ if there exists $\lambda>0$ such that
$x+\lambda v\in \intr K$. For $v\in\R^d\setminus\{o\}$, denote by
$\mathcal{I}_K(v)$ the set of points in $\partial K$ that are illuminated by
$v$. The \emph{illumination number} $I(K)$ of $K$ is defined by
\begin{displaymath}
  I(K)=\min\left\{|D|\;\middle\vert\;
    D\subseteq\R^d\setminus\{o\},\ |D|<\infty,\text{ and }
    \partial K=\bigcup_{v\in D}\mathcal{I}_K(v)\right\}.
\end{displaymath}
It is well known that $I(K)\geq d+1$ for every convex body $K$ in $\R^d$ and that
equality holds if $K$ is a Euclidean ball in $\R^d$; see, e.g., \cite{BKhan,MS}.

The body $K$ has \emph{constant width} $\delta>0$ if
\begin{displaymath}
  \max_{x\in K}\ip{x}{v}-\min_{x\in K}\ip{x}{v}=\delta,\quad\forall v\in\Sph^{d-1}.
\end{displaymath}

General background on illumination and on its equivalent homothetic covering
formulations can be found in \cite{BKhan,MS}. For basic facts about bodies of
constant width, see \cite{CG,MMO}. Schramm \cite{Schramm} obtained an upper
bound for the illumination number of bodies of constant width in arbitrary
dimension. Spherical covering methods for the X-ray and illumination problems
were developed further in \cite{BK,BPR}, while recent work of Arman, Bondarenko,
and Prymak \cite{ABP} shows that illumination numbers of bodies of constant
width can be exponentially large in the dimension.

In three dimensions, Lassak \cite{Lassak} and Wei{\ss}bach \cite{Weissbach} proved
that every body of constant width can be illuminated by six directions. Further
proofs and extensions were given by Bezdek, L\'{a}ngi, Nasz\'{o}di, and Papez
\cite[Theorem~11.3 and Corollary~11.4]{BLNP} and by Bezdek and Kiss \cite{BK}.
The six-direction bound is also recorded in \cite{AKP}. The preprint \cite{AHZ}
announces the bound of eight for arbitrary three-dimensional convex bodies. The
conjecture that $I(K)=4$ for every three-dimensional body of constant width is
stated in \cite[Conjecture~2.7]{BKhan} and \cite[Conjecture~3.3.5]{BezdekBook};
see also \cite[Section~6]{LO}.

Write
$B(c,\varrho)=\left\{x\in\R^d\;\middle\vert\;\norm{x-c}\leq\varrho\right\}$. The
\emph{circumradius} $\gamma(K)$ of a convex body $K$ in $\R^d$ is the least
$\varrho>0$ such that there exists $c\in \R^d$ satisfying $K\subseteq
B(c,\varrho)$. Let $\mathcal{C}^d$ denote the set of all convex bodies $K$ of
constant width $1$ satisfying $K\subseteq B(o,\gamma(K))$. Since the
illumination number is invariant under translations and positive homotheties, we
may restrict our considerations to members of $\mathcal{C}^d$.

For $d\geq 2$, Wei{\ss}bach proved that $K\in\mathcal{C}^d$ can be covered by $d+1$
smaller positive homothetic copies if
\begin{displaymath}
  \gamma(K)<\sqrt{\frac{d}{2d+2}}\sqrt{\frac{d}{2d-2}};
\end{displaymath}
see \cite[Satz~2, p.~121]{WeissbachRadius}. It follows that a body
$K\in\mathcal{C}^3$ with $\gamma(K)<\sqrt{9/32}$ can be illuminated by $4$
directions. Under a boundary regularity assumption, Bikeev
\cite[Theorem~7]{Bikeev} obtained the same radius condition by estimating the
angle between a diameter and the segment joining one of its endpoints to the
circumcenter. The following theorem answers the conjecture affirmatively.

\begin{theorem}
  \label{thm:main}
  If $K\subset\R^3$ is a convex body of constant width, then $I(K)=4$.
\end{theorem}

Pullagurla \cite[Theorem~1]{Pullagurla} gives a computer-assisted proof of
Theorem~\ref{thm:main} by considering the spherical diameters of the sets of
unit outer normals. We prove Theorem~\ref{thm:main} in the stronger form of
Theorem~\ref{thm:common}, in which four directions suffice for a whole family
of bodies with prescribed contact points.

By the equivalence between illumination and covering by smaller positive
homothetic copies (see \cite{BKhan,MS}), Theorem~\ref{thm:main} has the
following covering formulation. For every three-dimensional convex body $K$ of
constant width, four is the least integer $m$ for which $m$ translates of
$\lambda K$ cover $K$ for some $\lambda\in(0,1)$.

As noted in \cite[Section~3.3]{BezdekBook}, Theorem~\ref{thm:main} implies the
classical affirmative answer to Borsuk's question in dimension three. The
\emph{diameter} of a nonempty bounded set $A$ is
$\diam A=\sup\left\{\norm{x-y}\;\middle\vert\;x,y\in A\right\}$.

\begin{corollary}
  \label{cor:borsuk}
  For every nonempty bounded set $A\subseteq\R^3$ with $\diam A>0$, there is a partition
  of $A$ into at most four nonempty sets of diameter less than $\diam A$.
\end{corollary}

\begin{proof}
  Put $\delta=\diam A$. By \cite[Theorem~32.1, p.~227]{BMS}, there is a convex body
  $K$ of constant width $\delta$ containing $A$. By the covering formulation
  of Theorem~\ref{thm:main}, there are $\lambda\in(0,1)$ and vectors
  $v_1,\ldots,v_4$ such that
  \begin{displaymath}
    K\subseteq\bigcup_{i\in[4]}(\lambda K+v_i).
  \end{displaymath}
  Assign each $x\in A$ to the least $i\in[4]$ for which $x\in\lambda K+v_i$.
  The nonempty classes form a partition of $A$ into at most four sets.
  Each class lies in a translate of $\lambda K$ and hence has diameter at most
  $\lambda\diam K=\lambda\delta<\delta$.
\end{proof}

The \emph{shadow boundary} of a convex body $K$ in a given direction consists
of the points of $\partial K$ lying on a supporting line of $K$ parallel to
that direction. If $K$ has constant width in $\R^3$, the four directions that
illuminate $\partial K$ by Theorem~\ref{thm:main} also illuminate every shadow
boundary of $K$. This answers the first part of Question~1 in \cite{LO} affirmatively.

In the proof of Theorem~\ref{thm:common}, we distinguish three ranges of the
circumradius. For small circumradius, a single common contact point suffices
to choose the four directions
(Proposition~\ref{prop:onecontact}). For large circumradius, we choose four
common contact points whose convex hull contains $o$ in its interior. The outer
facet normals of this tetrahedron suffice (Corollary~\ref{cor:large}).
In the intermediate range, the outer facet normals of the tetrahedron formed
by the four common contact points suffice if the distance from $o$ to each
of its facet planes is greater than $\gamma(K)^2/2$
(Proposition~\ref{prop:facets}). In the remaining cases,
Proposition~\ref{prop:regularplane} uses three contact points and a unit
normal $n$ to their plane. The direction $n$ illuminates the lower endpoints
of the nondegenerate chords parallel to $n$. Three further directions
illuminate all upper endpoints, including those of degenerate chords
(Lemmas~\ref{lem:upper-half} and~\ref{lem:lower-half}). The proof of
Lemma~\ref{lem:lower-half} uses a planar partition and
Lemma~\ref{lem:two-components} to reduce the argument to the finite
comparisons in Lemma~\ref{lem:finite-comparisons}.

\bigskip

In the sequel, we denote by $\relint A$ the \emph{relative interior} of a set
$A$, by $\aff A$ its \emph{affine hull}, and by $\lin A$ its \emph{linear hull}.
The distance from a point $x$ to a nonempty set $A$ is denoted by $d(x,A)$.
For each nonzero vector $u$, put $\widehat{u}=u/\norm{u}$.
For nonzero vectors $v$ and $w$, let $\angle(v,w)\in[0,\pi]$ denote the angle between $v$
and $w$.

For a finite set $S$ of vectors, denote by $\pos S$ the set of all nonnegative
linear combinations of the members of $S$. For $v\ne o$, $\lin\{v\}$ is the
line through $o$ and $v$, and $\pos\{v\}$ is the ray from $o$ through $v$.
We say that $S$ \emph{positively
  spans} a linear subspace $L$ if $\pos S=L$. For a finite nonempty set
$S\subseteq L$ with $\dim L\geq1$, this is equivalent to $o$ being an interior
point of $\conv S$ with respect to $L$, or, equivalently, to $S$ not being
contained in any closed half-space of $L$ bounded by a hyperplane through $o$;
see \cite[Theorems~16.6 and~16.7]{BMS}.

Let $S=\{a_1,\ldots,a_k\}$ be a set of $k\geq2$ distinct nonzero vectors.
Following \cite[Section~16]{BMS}, we call $S$ \emph{positively dependent} if
$o$ is a convex combination of $a_1,\ldots,a_k$ with all coefficients positive.
The set $S$ is \emph{minimally dependent} if $\conv S$ is a
$(k-1)$-dimensional simplex with $o\in\relint\conv S$. By \cite[Theorems~16.1
and~16.2]{BMS}, $S$ is minimally dependent if and only if it is positively
dependent and $\dim\lin S=k-1$. In particular, every minimally dependent set $S$
positively spans $\lin S$, and multiplying its members by positive scalars
preserves minimal dependence. Moreover, $S$ is minimally dependent if and only
if $o\in\conv S$ and the convex hull of no proper subset of $S$ contains $o$;
see also \cite[Theorem~16.5]{BMS}.

For $K\in\mathcal{C}^3$ and $x\in\partial K$, let
\begin{displaymath}
  N_K(x)=\left\{w\in\Sph^2\;\middle\vert\;
    \ip{y-x}{w}\leq 0,\quad\forall y\in K\right\}
\end{displaymath}
be the set of \emph{unit outer normals} to $K$ at $x$. We use the criterion
\begin{equation}
  \label{eq:criterion}
  x\in\mathcal{I}_K(v)\quad\Longleftrightarrow\quad \max_{w\in N_K(x)}\ip{v}{w}<0;
\end{equation}
see \cite{BKhan,MS}. Consequently, if $v$ does not illuminate $x$, then there
exists $w\in N_K(x)$ such that $\ip{v}{w}\geq 0$.

Let $K\in\mathcal{C}^3$. Since $K$ is of constant width $1$, its diameter is
also $1$. A point of $K\cap \gamma(K)\Sph^2$ is called a
\emph{contact point}. For later use, we collect some basic facts about bodies of
constant width and their smallest enclosing balls; see \cite[Theorems 3.1.1,
3.4.1, and 3.4.2]{MMO}.

\begin{lemma}
  \label{lem:radius}
  Let $K\in\mathcal{C}^3$ and $\varrho=\gamma(K)$. Then
  \begin{equation}
    \label{eq:sandwich}
    \frac{1}{2}\leq\varrho\leq\sqrt{\frac{3}{8}}\quad\text{and}\quad B(o,1-\varrho)\subseteq K\subseteq B(o,\varrho).
  \end{equation}
  The set of contact points of $K$ contains a minimally dependent set. Moreover,
  \begin{equation}
    \label{eq:antipode}
    x-w\in K,\quad \forall x\in\partial K,\quad\forall w\in N_K(x).
  \end{equation}
\end{lemma}

The assertion concerning contact points follows from
\cite[Corollary~2.5(ii)]{BK2013} by choosing an inclusion-minimal set of
contact points whose convex hull contains $o$.

For $\varrho\geq1/2$ and $S\subseteq\varrho\Sph^2$, let
$\mathcal{C}(\varrho,S)$ be the family of all convex bodies $K$ of constant
width $1$ in $\R^3$ satisfying
\begin{displaymath}
  S\subseteq K\subseteq B(o,\varrho).
\end{displaymath}

\begin{theorem}
  \label{thm:common}
  Let $\varrho\geq1/2$ and $S\subseteq\varrho\Sph^2$ with $o\in\conv S$.
  There exists a set $D$ of four directions such that
  \begin{displaymath}
    \partial K=\bigcup_{v\in D}\mathcal{I}_K(v),\quad
    \forall K\in\mathcal{C}(\varrho,S).
  \end{displaymath}
\end{theorem}

\begin{proof}[Proof of Theorem~\ref{thm:main} assuming Theorem~\ref{thm:common}]
  Let $K\in\mathcal{C}^3$ and put $\varrho=\gamma(K)$. By
  Lemma~\ref{lem:radius}, there is a minimally dependent set $S$ of at most
  four contact points of $K$. Thus $o\in\conv S$ and
  $K\in\mathcal{C}(\varrho,S)$. Theorem~\ref{thm:common} gives $I(K)\leq4$.
  The reverse inequality holds for every convex body in $\R^3$.
\end{proof}

From Section~\ref{sec:notations} to Section~\ref{sec:four-directions}, we assume that
$K\in\mathcal{C}^3$ and $\varrho=\gamma(K)>1/2$.

\section{Contact points and rescaling}
\label{sec:notations}

Let $\left\{\varrho u_i\;\middle|\;i\in[k]\right\}$ be any minimally
dependent set of contact points of $K$, where $u_i\in\Sph^2$ for each $i\in[k]$.
Put $T=\conv\left\{u_i\;\middle|\;i\in[k]\right\}$. Since the vectors $u_1,\ldots,u_k$
are minimally dependent, $T$ is a $(k-1)$-dimensional simplex with $o\in\relint
T$ and $2\leq k\leq4$.

If $k=2$, then $u_2=-u_1$, which would imply $\diam K\geq\varrho\norm{u_1-u_2}
=2\varrho>1$, a contradiction. Thus, $k\in\{3,4\}$.

If $k=4$, then $o\in\intr T$. For each $i\in[4]$, let
$F_i=\conv\left\{u_j\;\middle\vert\;j\in[4]\setminus\{i\}\right\}$ be the facet
of $T$ opposite $u_i$. Denote by $c_i$ its unit outer normal and put
$\eta_i=d(o,\aff F_i)$. Thus
\begin{displaymath}
  T=\bigcap_{i=1}^4\left\{z\in\R^3\;\middle\vert\;\ip{c_i}{z}\leq\eta_i\right\}.
\end{displaymath}
We may assume that
\begin{displaymath}
  \eta:=\min_{i\in[4]}\eta_i=\eta_4.
\end{displaymath}
Set $n=c_4$. If $k=3$, put $\eta=0$ and let $n$ be a unit vector orthogonal to
$\aff T$. In both cases, $\ip{u_j}{n}=\eta,~\forall j\in[3]$ and $\eta<1$.

We have $\eta n\in\relint\conv\{u_1,u_2,u_3\}$. For $k=3$, this follows from
$o\in\relint T$ and $\eta=0$. For $k=4$, the choice of $\eta$ gives $\eta>0$ and
$B(o,\eta)\subseteq T$. Hence
\begin{displaymath}
  \eta n\in B(o,\eta)\cap\aff F_4\subseteq T\cap\aff F_4=F_4.
\end{displaymath}
The affine hull of every facet of $T$ containing $\eta n$ supports $B(o,\eta)$
at $\eta n$. Since the ball has a unique supporting plane at this point, no
other facet of $T$ contains $\eta n$. Thus $\eta n\in\relint F_4$.

For each $j\in[3]$, let $t_j\in\Sph^2\cap n^\perp$ be defined by
\begin{equation}
  \label{eq:decomposition}
  u_j=\sqrt{1-\eta^2}\,t_j+\eta n.
\end{equation}
The triangle $\conv\{u_1,u_2,u_3\}$ is $T$ when $k=3$ and the facet $F_4$ of $T$
when $k=4$. In both cases its affine hull is the plane $\eta n+n^\perp$. Since
$0\leq\eta<1$, the map $y\mapsto(y-\eta n)/\sqrt{1-\eta^2}$ is an affine
bijection from $\eta n+n^\perp$ onto $n^\perp$. By \eqref{eq:decomposition}, the
map sends $u_j$ to $t_j$ for each $j\in[3]$ and sends $\eta n$ to $o$. Since
affine bijections preserve relative interiors and $\eta n\in\relint
\conv\{u_1,u_2,u_3\}$, the image $\conv\{t_1,t_2,t_3\}$ of
$\conv\{u_1,u_2,u_3\}$ is a triangle with $o$ in its interior relative to
$n^\perp$, so $\{t_1,t_2,t_3\}$ is minimally dependent by definition. Every ray
from $o$ in $n^\perp$ meets this triangle at a point distinct from $o$. Thus
$\pos\{t_1,t_2,t_3\}=n^\perp$.

\begin{lemma}
  \label{lem:contact}
  List $t_1,t_2,t_3$ in cyclic order and let $\theta_j$ be the angle between
  $t_j$ and $t_{j+1}$, with indices taken modulo three.
  \begin{enumerate}
  \item The angles satisfy
    \begin{equation}
      \label{eq:angles}
      0<\theta_j<\pi,\quad\forall j\in[3]\quad\text{and}\quad\sum_{j\in[3]}\theta_j=2\pi.
    \end{equation}
  \item For any two distinct indices $i,j\in[3]$, we have
    $\varrho\sqrt{1-\eta^2}\norm{t_i-t_j}\leq 1$. Moreover,
    \begin{equation}
      \label{eq:planar-radius}
      \varrho^2(1-\eta^2)\leq\frac{1}{3}.
    \end{equation}
  \end{enumerate}
\end{lemma}

\begin{proof}
  Since $t_1,t_2,t_3$ positively span $n^\perp$, they are not contained in any
  closed half-plane of $n^\perp$ whose boundary contains $o$. Hence each of the
  three successive angular gaps is strictly between $0$ and $\pi$, which yields
  \eqref{eq:angles}.

  By \eqref{eq:decomposition}, for any two distinct indices $i,j\in[3]$ we have
  \begin{displaymath}
    \varrho\sqrt{1-\eta^2}\norm{t_i-t_j}=\varrho\norm{u_i-u_j}\leq\diam K=1.
  \end{displaymath}
  By \eqref{eq:angles}, there is an index $j_0\in[3]$ such that
  $\theta_{j_0}\geq2\pi/3$. Therefore,
  \begin{displaymath}
    1\geq\varrho\sqrt{1-\eta^2}\norm{t_{j_0}-t_{j_0+1}} =2\varrho\sqrt{1-\eta^2}\sin\frac{\theta_{j_0}}{2} \geq\sqrt{3}\varrho\sqrt{1-\eta^2},
  \end{displaymath}
  which yields \eqref{eq:planar-radius}.
\end{proof}

Fix $x\in\partial K$. By \eqref{eq:sandwich} and $\diam K=1$,
$K\subseteq B(o,\varrho)\cap B(x,1)$. Thus every contact point of $K$ lies in
$\partial B(o,\varrho)\cap B(x,1)$.
For each $w\in N_K(x)$, \eqref{eq:antipode} and $\norm{w}=1$ give
$x-w\in B(o,\varrho)\cap\partial B(x,1)$.

Since $1-\varrho\leq\norm{x}\leq\varrho$, the spheres $\partial B(o,\varrho)$
and $\partial B(x,1)$ are internally tangent when $\norm{x}=1-\varrho$ and
intersect in a circle when $\norm{x}>1-\varrho$. Put
\begin{equation}
  \label{eq:x-conventions-1}
  \beta_x=\frac{\norm{x}^2+1-\varrho^2}{2},\quad \alpha_x=\frac{1-\varrho^2-\norm{x}^2}{2}, \quad\text{and}\quad \iota_x=\sqrt{\norm{x}^2-\beta_x^2}.
\end{equation}
Since $0<1-\norm{x}\leq\varrho<1$, we have $\beta_x>0$ and
\begin{displaymath}
  2(\norm{x}-\beta_x)=\varrho^2-(1-\norm{x})^2\geq0.
\end{displaymath}
Thus $0<\beta_x\leq\norm{x}$, so $\iota_x$ is real. Moreover, $\iota_x=0$
if and only if $\beta_x=\norm{x}$, which holds precisely when $\norm{x}=1-\varrho$.
When $\iota_x>0$, put
\begin{equation}
  \label{eq:x-conventions-2}
  z_x=\frac{x}{\iota_x}\quad\text{and}\quad \sigma_x=\frac{\alpha_x}{\varrho\iota_x}.
\end{equation}

\begin{figure}[!htb]
  \centering
  \begin{tikzpicture}[font=\small, line cap=round, line join=round]
    \pgfmathsetmacro{\figRadius}{sqrt(3/8)}
    \pgfmathsetmacro{\angX}{acos(1/(2*\figRadius))}
    \pgfmathsetmacro{\angO}{2*\angX}
    \begin{scope}[scale=1.75]
      \coordinate (X) at (0,0);
      \coordinate (O) at (\figRadius,0);
      \coordinate (P) at (-\angX:1);
      \coordinate (Q) at (\angX:1);
      \fill[black!7] (P) arc (-\angX:\angX:1)
        arc (\angO:360-\angO:\figRadius) -- cycle;
      \draw[thin,gray,dashed] (Q) arc (\angX:360-\angX:1)
        (P) arc (-\angO:\angO:\figRadius);
      \draw[thick] (P) arc (-\angX:\angX:1)
        arc (\angO:360-\angO:\figRadius);
      \draw (X) -- (O) -- node[midway,right=-2pt] {$\varrho$} (P)
        -- node[midway,below left=-3pt] {$1$} (X);
      \draw (X) -- node[midway,above left=-3pt] {$1$} (Q)
        -- node[midway,right=-2pt] {$\varrho$} (O);
      \foreach \v in {X,O,P,Q} \node[circle,fill,inner sep=1.35pt] at (\v) {};
      \node[left=6pt] at (X) {$x$};
      \node[right] at (O) {$o$};
      \node[below right] at (P) {$p$};
    \end{scope}
    \begin{scope}[shift={(7.1cm,.85cm)},scale=3.1,
        dimension/.style={thin,draw=black!70,<->},
        extension/.style={very thin,draw=black!50}]
      \coordinate (O) at (0,0);
      \coordinate (X) at ({180+\angX}:\figRadius);
      \coordinate (P) at ($(X)+(1,0)$);
      \coordinate (A) at (O |- X);
      \coordinate (B) at ($(O)!(X)!(P)$);
      \pgfmathsetmacro{\dilationFactor}{1/sqrt(\figRadius^2-1/4)}
      \foreach \point/\dilated in {X/Z,P/dilatedP,A/dilatedA,B/dilatedB}
        \coordinate (\dilated) at ($(O)!\dilationFactor!(\point)$);

      \fill[black!15] (O) -- (X) -- (P) -- cycle;
      \draw[thick] (O) -- (Z) -- (dilatedP) -- cycle;
      \draw[thick] (X) -- node[midway,below] {$\beta_x$} (A) -- (P);
      \draw (O) -- (dilatedA)
        (X) -- node[left] {$\iota_x/\varrho$} (B)
        (Z) -- node[left] {$1/\varrho$} (dilatedB);
      \draw[dashed] (O) -- (dilatedB);

      \coordinate (iotaMark) at (.79,0);
      \coordinate (unitMark) at (1.56,0);
      \draw[extension] ($(O)+(.04,0)$) -- ($(unitMark)+(.04,0)$)
        ($(P)+(.04,0)$) -- ($(iotaMark |- A)+(.04,0)$)
        ($(dilatedP)+(.04,0)$) -- ($(unitMark |- dilatedA)+(.04,0)$);
      \draw[dimension] (iotaMark) -- node[right,text=black] {$\iota_x$} (iotaMark |- A);
      \draw[dimension] (unitMark) -- node[right,text=black] {$1$} (unitMark |- dilatedA);

      \pgfmathsetmacro{\normalAngle}{90-\angX}
      \draw[extension] ($(O)+(\normalAngle:.04)$) -- ($(O)+(\normalAngle:.56)$)
        ($(B)+(\normalAngle:.04)$) -- ($(B)+(\normalAngle:.28)$)
        ($(dilatedB)+(\normalAngle:.04)$) -- ($(dilatedB)+(\normalAngle:.56)$);
      \draw[dimension] ($(B)+(\normalAngle:.25)$) -- ($(O)+(\normalAngle:.25)$)
        node[right=2pt,text=black] {$\alpha_x/\varrho$};
      \draw[dimension] ($(dilatedB)+(\normalAngle:.53)$) --
        node[above right,text=black] {$\sigma_x$} ($(O)+(\normalAngle:.53)$);
      \foreach \foot in {A,dilatedA}
        \draw[thin] (\foot) ++(0,.045) -- ++(.045,0) -- ++(0,-.045);
      \foreach \foot/\vertex in {B/X,dilatedB/Z} {
        \coordinate (U) at ($(\foot)!.045cm!(\vertex)$);
        \coordinate (V) at ($(\foot)!.045cm!(O)$);
        \draw[thin] (U) -- ($(U)+(V)-(\foot)$) -- (V);
      }
      \foreach \v in {O,X,P,Z,dilatedP} \node[circle,fill,inner sep=1.35pt] at (\v) {};
      \foreach \v in {A,B,dilatedA,dilatedB} \node[circle,fill,inner sep=1pt] at (\v) {};
      \node[above] at (O) {$o$};
      \node[below=3pt] at (X) {$x$};
      \node[above right] at (P) {$p$};
      \node[below right] at (A) {$a$};
      \node[above] at (B) {$b$};
      \node[below left] at (Z) {$z_x$};
      \node[below right] at (dilatedP) {$p/\iota_x$};
      \node[below] at (dilatedA) {$a/\iota_x$};
      \node[above left] at (dilatedB) {$b/\iota_x$};
    \end{scope}
  \end{tikzpicture}
  \caption{A section of the two balls for $\norm{x}=\varrho=\sqrt{3/8}$ (left).
    The right panel shows the triangle
    $oxp$ (shaded) and its image under dilation about $o$ by $1/\iota_x$.
    The feet of the perpendiculars from $o$ to the two bases satisfy
    $\norm{a}=\iota_x$ and $\norm{a/\iota_x}=1$. Projecting $x$ and $z_x$ onto
    $\lin\{p\}$ gives $b$ and $b/\iota_x$, with $\norm{b}=\alpha_x/\varrho$
    and $\norm{b/\iota_x}=\sigma_x$.}
  \label{fig:rescaling}
\end{figure}
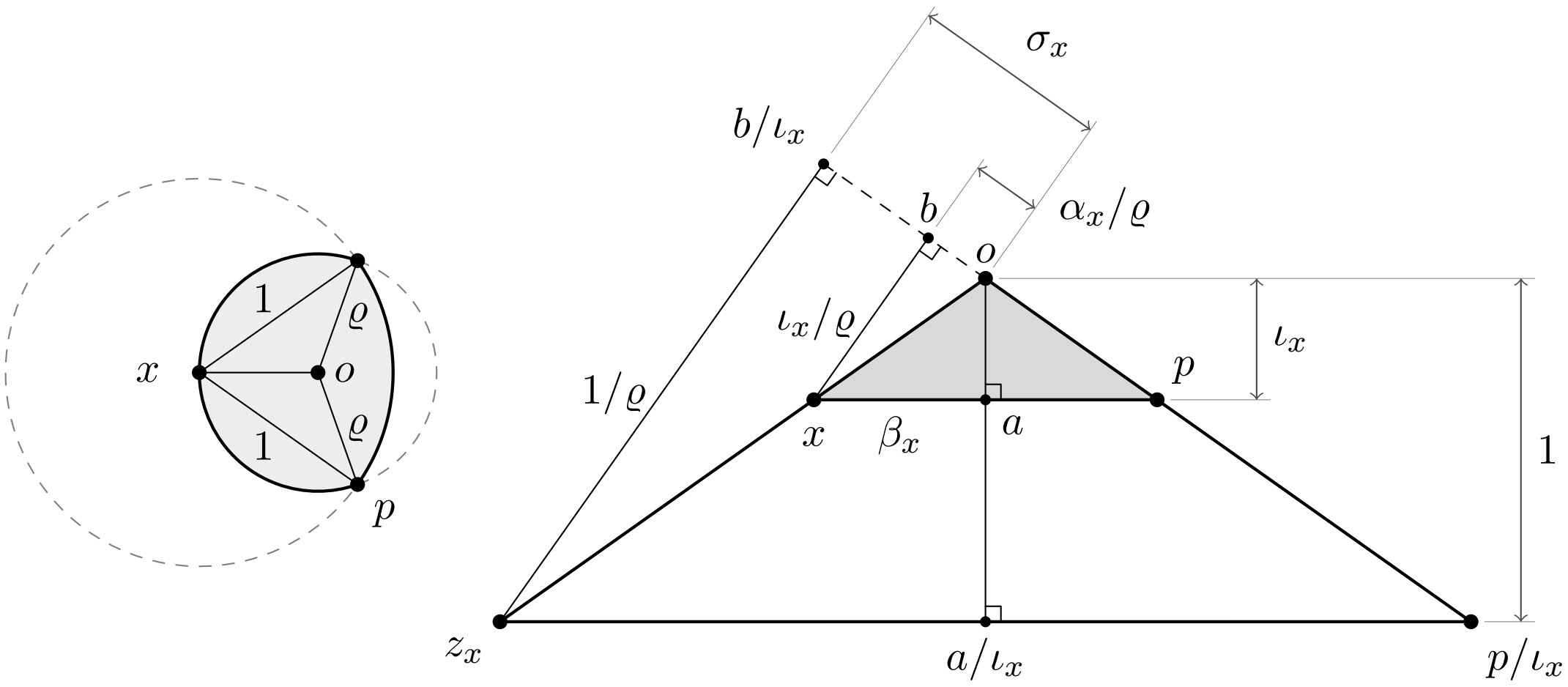

Suppose that $\iota_x>0$ and choose a point $p$ on the circle
$\partial B(o,\varrho)\cap\partial B(x,1)$
(see Figure~\ref{fig:rescaling}). Let $a$ be the orthogonal projection of $o$
onto the line through $x$ and $p$. Since $\norm{x-p}=1$ and $\norm{p}=\varrho$,
we have $\norm{x-a}=\ip{x}{x-p}=\beta_x$. By the Pythagorean theorem,
$\norm{a}=\sqrt{\norm{x}^2-\beta_x^2}=\iota_x>0$. With $[x,p]$ as base, the
triangle $oxp$ has area $\iota_x/2$. Taking $[o,p]$ as base instead gives
$d(x,\lin\{p\})=\iota_x/\varrho$.

Let $b$ be the orthogonal projection of $x$ onto $\lin\{p\}$.
Expanding $\norm{x-p}^2=1$ and using $\norm{p}=\varrho$ gives
$2\ip{x}{p}=\norm{x}^2+\varrho^2-1=-2\alpha_x$.
By \eqref{eq:sandwich}, $\norm{x}^2+\varrho^2\leq2\varrho^2<1$, so
$\ip{x}{p}<0$. Thus $b=-(\alpha_x/\varrho^2)p$ lies on the ray
$\pos\{-p\}$ at distance $\alpha_x/\varrho$ from $o$.
The dilation about $o$ by $1/\iota_x$ in Figure~\ref{fig:rescaling} maps $x$ to
$z_x$ and $p$ to $p/\iota_x$. The perpendicular from $o$ to the line
through $z_x$ and $p/\iota_x$ has foot $a/\iota_x$ and length $1$.
The orthogonal projection of $z_x$ onto $\lin\{p\}$ is
$b/\iota_x$, and
\begin{displaymath}
  \norm{b/\iota_x}=\sigma_x\quad\text{and}\quad
  d(z_x,\pos\{-p\})=\norm{z_x-b/\iota_x}=\frac{1}{\varrho}.
\end{displaymath}

\begin{lemma}
  \label{lem:scalars}
  Let $x\in\partial K$. The quantities in \eqref{eq:x-conventions-1} satisfy
  $0<\alpha_x<\beta_x$ and $\iota_x\geq0$. If $\iota_x=0$, then
  $N_K(x)=\{\widehat{x}\}$ and every finite set $D\subseteq\R^3\setminus\{o\}$
  that positively spans $\R^3$ contains a direction that illuminates $x$.

  Suppose that $\iota_x>0$ and let $z_x$ and $\sigma_x$ be as in
  \eqref{eq:x-conventions-2}. Then $\sigma_x>0$ and
  \begin{equation}
    \label{eq:normalized-1}
    \norm{z_x}^2-\sigma_x^2=\frac{1}{\varrho^2}.
  \end{equation}
  For every contact point $\varrho u$ of $K$,
  \begin{equation}
    \label{eq:normalized-2}
    \ip{u}{z_x}\geq-\sigma_x\quad\text{and}\quad
    d^2(z_x,\pos\{-u\})\geq\frac{1}{\varrho^2}.
  \end{equation}
  If $q\in\R^3\setminus\{o\}$ and $-q$ does not illuminate $x$, then
  \begin{equation}
    \label{eq:normalized-3}
    \ip{q}{z_x}\leq\norm{q}.
  \end{equation}
  Moreover,
  \begin{equation}
    \label{eq:radial}
    \frac{\sigma_x}{\norm{z_x}}\geq\frac{1-2\varrho^2}{2\varrho^2},
    \quad\norm{z_x}^2\geq\frac{4\varrho^2}{4\varrho^2-1},
  \end{equation}
  and
  \begin{equation}
    \label{eq:psi}
    \norm{x}=\sqrt{1-\frac{1}{\norm{z_x}^2}} -\sqrt{\varrho^2-\frac{1}{\norm{z_x}^2}}.
  \end{equation}
\end{lemma}

\begin{proof}
  By \eqref{eq:sandwich}, we have
  \begin{equation}
    \label{eq:bounds-psi}
    0<1-\varrho\leq\norm{x}\leq\varrho \leq\sqrt{3/8}<1.
  \end{equation}
  Hence $2\alpha_x=1-\varrho^2-\norm{x}^2\geq1-2\varrho^2>0$ and
  $\beta_x-\alpha_x=\norm{x}^2>0$. For every $w\in N_K(x)$, we have
  $x-w\in K\subseteq B(o,\varrho)$ by \eqref{eq:antipode}. Expanding
  $\norm{x-w}^2\leq\varrho^2$ and using $\norm{w}=1$ gives
  \begin{equation}
    \label{eq:beta}
    \beta_x\leq\ip{x}{w}\leq\norm{x},\quad\forall w\in N_K(x).
  \end{equation}
  If $\iota_x=0$, then $\beta_x=\norm{x}$, so equality in the Cauchy--Schwarz
  inequality in \eqref{eq:beta} gives $N_K(x)=\{\widehat{x}\}$. If $D$
  positively spans $\R^3$, then $-x\in\pos D$. Since $\ip{-x}{x}<0$, some
  $v\in D$ satisfies $\ip{v}{x}<0$ and thus illuminates $x$ by \eqref{eq:criterion}.

  Suppose that $\iota_x>0$. Then $\sigma_x=\alpha_x/(\varrho\iota_x)>0$.
  Choose $p\in\partial B(o,\varrho)\cap\partial B(x,1)$ and let $b$ be the
  orthogonal projection of $x$ onto $\lin\{p\}$. The rescaling of the triangle
  $oxp$ gives $\norm{b/\iota_x}=\sigma_x$ and $\norm{z_x-b/\iota_x}=1/\varrho$.
  Since $b/\iota_x$ is the projection of $z_x$ onto $\lin\{p\}$, the Pythagorean
  theorem gives \eqref{eq:normalized-1}.

  Let $\varrho u$ be a contact point of $K$. Since $x,\varrho u\in K$ and $\diam
  K=1$, $\norm{x-\varrho u}\leq 1$. Expanding $\norm{x-\varrho u}^2$ with
  $\norm{u}=1$ and using $2\alpha_x=1-\norm{x}^2-\varrho^2$, we obtain
  \begin{displaymath}
    0\leq 1-\norm{x-\varrho u}^2
    =1-\norm{x}^2-\varrho^2+2\varrho\ip{x}{u}
    =2\bigl(\alpha_x+\varrho\ip{x}{u}\bigr).
  \end{displaymath}
  In particular, $\varrho\ip{x}{u}\geq-\alpha_x$. It follows that
  \begin{displaymath}
    \ip{u}{z_x}+\sigma_x
    =\frac{\varrho\ip{x}{u}+\alpha_x}{\varrho\iota_x}
    =\frac{1-\norm{x-\varrho u}^2}{2\varrho\iota_x}\geq0.
  \end{displaymath}
  Thus $\ip{u}{z_x}=-\sigma_x$ precisely when $\varrho u\in\partial B(x,1)$.
  Let $y$ be the point of the ray $\pos\{-u\}$ nearest to $z_x$.
  If $\ip{z_x}{u}<0$, then the orthogonal projection of $z_x$ onto $\lin\{u\}$
  lies on $\pos\{-u\}$, so $y=\ip{z_x}{u}u$. If $\ip{z_x}{u}\geq0$, then $y=o$.
  In both cases, the segment $[o,y]$ has length
  $\norm{y}=\max\{-\ip{z_x}{u},0\}\leq\sigma_x$.
  Since $\ip{z_x-y}{y}=0$, \eqref{eq:normalized-1} gives
  \begin{displaymath}
    d^2(z_x,\pos\{-u\})=\norm{z_x-y}^2
    =\norm{z_x}^2-\norm{y}^2
    \geq\norm{z_x}^2-\sigma_x^2
    =\frac{1}{\varrho^2}.
  \end{displaymath}
  If $q\ne o$ and $-q$ does not illuminate $x$, then \eqref{eq:criterion}
  gives a $w\in N_K(x)$ with $\ip{q}{w}\leq0$. Since $\ip{x}{w}\geq\beta_x>0$
  by \eqref{eq:beta}, we have
  \begin{displaymath}
    \ip{q}{x}\leq\ip{q}{x-\ip{x}{w}w}
    \leq\norm{q}\sqrt{\norm{x}^2-\ip{x}{w}^2}\leq\norm{q}\iota_x.
  \end{displaymath}
  Dividing by $\iota_x$ gives \eqref{eq:normalized-3}.

  By \eqref{eq:bounds-psi}, we have $\norm{x}\leq\varrho$ and $1-2\varrho^2>0$.
  Thus
  \begin{displaymath}
    \frac{\sigma_x}{\norm{z_x}}=\frac{1-\varrho^2-\norm{x}^2}{2\varrho\norm{x}} \geq\frac{1-2\varrho^2}{2\varrho^2}.
  \end{displaymath}
  By \eqref{eq:normalized-1},
  \begin{displaymath}
    \frac{1}{\varrho^2}=\norm{z_x}^2-\sigma_x^2\leq\norm{z_x}^2\left(1-\frac{(1-2\varrho^2)^2}{4\varrho^4}\right)=\norm{z_x}^2\frac{4\varrho^2-1}{4\varrho^4}.
  \end{displaymath}
  Since $\varrho>1/2$, this proves \eqref{eq:radial}.

  Finally, the definition of $\iota_x$ and \eqref{eq:normalized-1} give
  \begin{equation}
    \label{eq:identities}
    \beta_x^2+\iota_x^2=\norm{x}^2\quad\text{and}\quad
    \alpha_x^2+\iota_x^2=\varrho^2\norm{x}^2.
  \end{equation}
  Since $\alpha_x$ and $\beta_x$ are positive and $\beta_x-\alpha_x=\norm{x}^2$,
  we obtain
  \begin{displaymath}
    \norm{x}=\frac{\beta_x-\alpha_x}{\norm{x}}
    =\sqrt{1-\frac{\iota_x^2}{\norm{x}^2}}
    -\sqrt{\varrho^2-\frac{\iota_x^2}{\norm{x}^2}}.
  \end{displaymath}
  Substituting $\iota_x/\norm{x}=1/\norm{z_x}$ yields \eqref{eq:psi}.
\end{proof}

For a finite set $D\subseteq\R^3\setminus\{o\}$ that positively spans $\R^3$,
put
\begin{displaymath}
  Q_D=\conv\left\{-\widehat{v}\;\middle\vert\;v\in D\right\}.
\end{displaymath}
Negating every vector in $D$ gives $\pos(-D)=-(\pos D)=\R^3$.
Dividing each vector in $-D$ by its norm preserves this positive hull,
so $o\in\intr Q_D$. The polar body of $Q_D$ is
\begin{displaymath}
  Q_D^\circ=\left\{z\in\R^3\;\middle\vert\;
    \ip{-v}{z}\leq\norm{v},\quad\forall v\in D\right\};
\end{displaymath}
see \cite[Section~3]{BMS}. If $|D|=4$, then $Q_D$ and $Q_D^\circ$ are
tetrahedra. For $x\in\partial K\setminus\bigcup_{v\in D}\mathcal{I}_K(v)$,
Lemma~\ref{lem:scalars} gives $\iota_x>0$. Taking $q=-v$ in
\eqref{eq:normalized-3} for each $v\in D$ gives $z_x\in Q_D^\circ$.

\begin{proposition}
  \label{prop:facets}
  If $k=4$ and $4\eta^2>\varrho^2$, then $D=\{c_1,c_2,c_3,c_4\}$ illuminates
  $\partial K$.
\end{proposition}

\begin{proof}
  Since $T$ is bounded, there is no nonzero vector $z$ satisfying
  $\ip{c_i}{z}\leq 0,~\forall i\in[4]$ (otherwise $T+\pos\{z\}\subseteq T$).
  Thus $D$ positively spans $\R^3$ and, since $|D|=4$, it is minimally
  dependent.

  Suppose that $x\in\partial K\setminus\bigcup_{v\in D}\mathcal{I}_K(v)$.
  By Lemma~\ref{lem:scalars}, $\iota_x>0$. Put $s=-\eta z_x$.
  Taking $q=-c_i$ in \eqref{eq:normalized-3} gives
  \begin{displaymath}
    \ip{c_i}{s}=-\eta\ip{c_i}{z_x}\leq\eta\leq\eta_i,\quad \forall i\in[4].
  \end{displaymath}
  Thus $s\in T$. Since each $\varrho u_i$ is a contact point,
  \eqref{eq:normalized-2} gives $\ip{u_i}{s}\leq\eta\sigma_x$ for each
  $i\in[4]$. Since $T=\conv\{u_1,u_2,u_3,u_4\}$, we have
  \begin{displaymath}
    \norm{s}^2=\ip{s}{s}\leq\max_{i\in[4]}\ip{u_i}{s}\leq\eta\sigma_x.
  \end{displaymath}
  Consequently, $\eta^2\sigma_x^2\geq\norm{s}^4$. Since
  $\norm{s}^2=\eta^2\norm{z_x}^2$, by \eqref{eq:normalized-1}, we obtain
  \begin{equation}
    \label{eq:hdomain}
    \frac{\eta^2}{\varrho^2}=\norm{s}^2-\eta^2\sigma_x^2\leq\norm{s}^2-\norm{s}^4\leq\frac{1}{4}.
  \end{equation}
  This contradicts $4\eta^2>\varrho^2$.
\end{proof}

\begin{corollary}
  \label{cor:large}
  If $\varrho^2>2-2\sqrt{6}/3$, then $k=4$ and $\{c_i \mid i\in[4]\}$
  illuminate $\partial K$.
\end{corollary}

\begin{proof}
  Since $2-2\sqrt{6}/3>1/3$, \eqref{eq:planar-radius} implies that $\eta>0$.
  Hence $k=4$. The inequality \eqref{eq:planar-radius} also shows that
  \begin{displaymath}
    4\eta^2-\varrho^2\geq4-\frac{4}{3\varrho^2}-\varrho^2.
  \end{displaymath}
  If $2-2\sqrt{6}/3<\varrho^2\leq 3/8$, the right-hand side in the inequality
  above is positive. Hence Proposition~\ref{prop:facets} applies.
\end{proof}

The following construction will be used in Sections~\ref{sec:small} and
\ref{sec:regular}. Let $E$ be a two-dimensional linear subspace of $\R^3$. Three
unit vectors $r_1,r_2,r_3\in E$ are said to be \emph{equally spaced} if
$\ip{r_i}{r_j}=-1/2,~\forall i,j\in[3]\text{ with }i\ne j$.

\begin{lemma}
  \label{lem:equally-spaced}
  Let $E$ be a two-dimensional linear subspace of $\R^3$ and $r_1,r_2,r_3\in E$
  be equally spaced unit vectors. Put
  $P=\conv\left\{2r_i\;\middle\vert\;i\in[3]\right\}$. Then
  \begin{displaymath}
    \sum_{i\in[3]}r_i=o\quad\text{and}\quad\pos\{r_i \mid i\in[3]\}=E.
  \end{displaymath}
  In particular, $o\in\relint P$. Moreover,
  \begin{equation}
    \label{eq:planar-halfspaces}
    P=\left\{v\in E\;\middle\vert\;\ip{-r_i}{v}\leq 1,\quad\forall i\in[3]\right\},
  \end{equation}
  and
  \begin{equation}
    \label{eq:equally-spaced-bound}
    \max_{i\in[3]}\ip{r_i}{v}\geq\frac{\norm{v}}{2},\quad\forall v\in E.
  \end{equation}

  For $n\in\Sph^2\cap E^\perp$ and $\epsilon>0$, put
  \begin{displaymath}
    D_\epsilon=\{n\}\cup\left\{r_i-\epsilon n\;\middle\vert\;i\in[3]\right\}
    \quad\text{and}\quad L(\zeta)=\sqrt{1+\epsilon^2}-\epsilon\zeta.
  \end{displaymath}
  Then $D_\epsilon$ is minimally dependent and positively spans $\R^3$.
  Furthermore,
  \begin{equation}
    \label{eq:equally-spaced-sections}
    Q_{D_\epsilon}^{\circ}
    =\bigcup_{\zeta\in[-1,\sqrt{1+\epsilon^2}/\epsilon]}
    (L(\zeta)P+\zeta n).
  \end{equation}
\end{lemma}

\begin{proof}
  Since $r_1,r_2,r_3$ are equally spaced unit vectors, we have $\sum_{i\in[3]}r_i=o$. Since $r_1$ and $r_2$ are linearly independent, $\lin
  \{r_i \mid i\in[3]\}=E$. Moreover, each $-r_i$ is the sum of the other two
  vectors. Thus they positively span $E$, and $o\in\relint P$.

  For $\{i,j,k\}=[3]$, the line through $2r_j$ and $2r_k$ in $E$ has equation
  $\ip{-r_i}{v}=1$, whereas $\ip{-r_i}{2r_i}=-2<1$. This proves
  \eqref{eq:planar-halfspaces}. The consecutive angular gaps between
  $r_1,r_2,r_3$ are $2\pi/3$. Hence every nonzero vector $v\in E$ makes an angle
  of at most $\pi/3$ with at least one $r_i$. This yields
  \eqref{eq:equally-spaced-bound}; the case $v=o$ is immediate.

  Since $n\in D_\epsilon$ and $r_i=(r_i-\epsilon n)+\epsilon n,~\forall i\in[3]$,
  we have $\lin D_\epsilon=\R^3$. Moreover,
  \begin{displaymath}
    3\epsilon n+\sum_{i\in[3]}(r_i-\epsilon n)=o.
  \end{displaymath}
  Dividing the coefficients by $3(1+\epsilon)$ gives a positive convex
  combination representing $o$. Since $D_\epsilon$ has four members and spans
  $\R^3$, it is minimally dependent and positively spans $\R^3$.

  Write $z=v+\zeta n$ with $v\in E$. Since
  $\norm{r_i-\epsilon n}=\sqrt{1+\epsilon^2},~\forall i\in[3]$,
  the definition of $Q_{D_\epsilon}^{\circ}$ shows
  that $z\in Q_{D_\epsilon}^{\circ}$ if and only if
  \begin{displaymath}
    \zeta\geq-1\quad\text{and}\quad
    \ip{-r_i}{v}\leq L(\zeta),\quad\forall i\in[3].
  \end{displaymath}
  Summing the three inequalities yields $L(\zeta)\geq0$, or equivalently,
  $\zeta\leq\sqrt{1+\epsilon^2}/\epsilon$. If $L(\zeta)>0$, then
  \eqref{eq:planar-halfspaces} shows that the three inequalities are equivalent
  to $v\in L(\zeta)P$. If $L(\zeta)=0$, then $\ip{-r_i}{v}\leq 0,~\forall
  i\in[3]$ and $\sum_{i\in[3]}\ip{-r_i}{v}=0$. Hence $\ip{-r_i}{v}=0,~\forall
  i\in[3]$. Since $\lin \{r_i\mid i\in[3]\}=E$, this is equivalent to $v=o$.
  These observations prove \eqref{eq:equally-spaced-sections}.
\end{proof}

\section{A single contact point}
\label{sec:small}

\begin{proposition}
  \label{prop:onecontact}
  Suppose that $\varrho^2<(1+\sqrt{2})/8$. Let $\varrho n$ be a contact point
  of $K$ and let $r_1,r_2,r_3$ be equally spaced unit vectors in $n^\perp$.
  Then the directions $-n$ and $r_i+(\varrho-1/(4\varrho))n$, $i\in[3]$,
  illuminate $\partial K$.
\end{proposition}

\begin{proof}
  Put $\epsilon=\varrho-1/(4\varrho)>0$. Then
  \begin{equation}
    \label{eq:epsilon-lambda}
    \sqrt{1+\epsilon^2}=\epsilon+\frac{1}{2\varrho}.
  \end{equation}
  By Lemma~\ref{lem:equally-spaced} with $-n$ in place of $n$, the four
  directions $-n$ and $r_i+\epsilon n$, $i\in[3]$, positively span $\R^3$.
  Suppose that none of these directions illuminates $x\in\partial K$.
  Then $\iota_x>0$ by Lemma~\ref{lem:scalars}. Applying \eqref{eq:normalized-3}
  with $q=n$ and with $q=-r_i-\epsilon n$ for each $i\in[3]$, we obtain
  \begin{equation}
    \label{eq:onecontact-bounds}
    \ip{z_x}{n}\leq1\quad\text{and}\quad
    \max_{i\in[3]}\ip{-r_i}{z_x}\leq\sqrt{1+\epsilon^2}+\epsilon\ip{z_x}{n}.
  \end{equation}
  Applying \eqref{eq:equally-spaced-bound} to the orthogonal projection of
  $-z_x$ onto $n^\perp$ gives $d(z_x,\lin\{n\})\leq2\max_{i\in[3]}\ip{-r_i}{z_x}$.
  Thus \eqref{eq:epsilon-lambda} and \eqref{eq:onecontact-bounds} give
  \begin{equation}
    \label{eq:onecontact-projection}
    d(z_x,\lin\{n\})\leq\frac{1}{\varrho}+2\epsilon\bigl(1+\ip{z_x}{n}\bigr).
  \end{equation}

  If $\ip{z_x}{n}<-1$, then the orthogonal projection of $z_x$ onto
  $\lin\{n\}$ lies on $\pos\{-n\}$, so \eqref{eq:onecontact-projection} gives
  \begin{displaymath}
    d(z_x,\pos\{-n\})=d(z_x,\lin\{n\})<\frac{1}{\varrho}.
  \end{displaymath}
  This contradicts \eqref{eq:normalized-2} since $\varrho n$ is a contact point.
  Thus $-1\leq\ip{z_x}{n}\leq1$, and \eqref{eq:onecontact-projection} gives
  $d(z_x,\lin\{n\})\leq1/\varrho+4\epsilon=4\varrho$.
  By \eqref{eq:radial} and the Pythagorean theorem,
  \begin{displaymath}
    \frac{4\varrho^2}{4\varrho^2-1}\leq\norm{z_x}^2
    =d^2(z_x,\lin\{n\})+\ip{z_x}{n}^2\leq16\varrho^2+1.
  \end{displaymath}
  Since $4\varrho^2-1>0$, this implies $(8\varrho^2-1)^2\geq2$,
  contrary to $1/4<\varrho^2<(1+\sqrt{2})/8$.
\end{proof}

\section{Three contact points}
\label{sec:regular}

For $n\in\Sph^2$, each line parallel to $n$ that meets $K$ cuts out a
chord $[a,b]$ with $b-a=\lambda n$, $\lambda\geq0$. We call $b$ the
\emph{upper endpoint} and, if $\lambda>0$, $a$ the \emph{lower endpoint}.

Every point strictly between $a$ and $b$ lies in $\intr K$. Indeed, a
supporting plane at such a point would contain both $a$ and $b$. For its
unit outer normal $w$, we would have $a-w\in K$ by \eqref{eq:antipode} and
$\norm{b-(a-w)}^2=1+\norm{b-a}^2>1$. This is impossible since
$\diam K=1$.
Thus $n$ illuminates precisely the lower endpoints. The set of upper
endpoints $\partial K\setminus\mathcal{I}_K(n)$ contains the shadow boundary
of $K$ in direction $n$. We distinguish the cases $\ip{x}{n}\geq0$ and
$\ip{x}{n}<0$ for an upper endpoint $x$.

\subsection{Auxiliary results}

For $x\in\partial K$ with $\iota_x>0$, substituting \eqref{eq:psi} into
$\iota_x=\norm{x}/\norm{z_x}$ gives
\begin{equation}
  \label{eq:iota-from-delta}
  \iota_x=\frac{\sqrt{\norm{z_x}^2-1}-\sqrt{\varrho^2\norm{z_x}^2-1}}{\norm{z_x}^2}=\frac{1-\varrho^2}{\sqrt{\norm{z_x}^2-1}+\sqrt{\varrho^2\norm{z_x}^2-1}}.
\end{equation}

\begin{lemma}
  \label{lem:two-components}
  Let $n,t\in\Sph^2$ be orthogonal and $x$ be a point in $\partial
  K\setminus\mathcal{I}_K(n)$ satisfying $\iota_x>0$. Suppose that $z_x=\kappa
  t-\xi n$ with $\kappa>0$ and $\xi\in[0,1]$. Put
  \begin{displaymath}
    \Omega=\sqrt{1+(4\varrho^2-1)(1-\xi^2)}.
  \end{displaymath}
  If $p_0\in K$ satisfies $\ip{p_0}{n}\geq 0$ and $\ip{p_0}{t}\geq 0$, then
  \begin{equation}
    \label{eq:two-components}
    \left(\ip{p_0}{t}+\frac{1}{\Omega}-\frac{\Omega}{2}\right)^2
    +\bigl(\ip{p_0}{n}+\iota_x\xi\bigr)^2\leq 1.
  \end{equation}
\end{lemma}

\begin{proof}
  By \eqref{eq:criterion}, there exists $w\in N_K(x)$ satisfying $\ip{w}{n}\geq
  0$. By \eqref{eq:antipode}, we have $y:=x-w\in K$. Since $z_x=\kappa t-\xi n$
  and $\xi\geq0$, \eqref{eq:beta} and \eqref{eq:identities} give
  \begin{equation}
    \label{eq:ip-w-t-1}
    \kappa\ip{w}{t}\geq\ip{w}{z_x}\geq\frac{\beta_x}{\iota_x}=\sqrt{\norm{z_x}^2-1}.
  \end{equation}
  By \eqref{eq:radial}, $\norm{z_x}^2-1\geq 1/(4\varrho^2-1)$. Since
  $\kappa^2=\norm{z_x}^2-\xi^2$, we have
  \begin{equation}
    \label{eq:ip-w-t-2}
    \frac{\kappa^2}{\norm{z_x}^2-1}=1+\frac{1-\xi^2}{\norm{z_x}^2-1}\leq 1+(4\varrho^2-1)(1-\xi^2)=\Omega^2.
  \end{equation}
  By \eqref{eq:ip-w-t-1} and \eqref{eq:ip-w-t-2}, we have $\ip{w}{t}\geq1/\Omega$.

  Since $\norm{x}\leq\varrho$, \eqref{eq:x-conventions-1} gives
  $0<\beta_x\leq1/2$. Using $\iota_x z_x=x$ and \eqref{eq:identities}, we obtain
  \begin{displaymath}
    \iota_x^2\kappa^2=\iota_x^2(\norm{z_x}^2-\xi^2)=(1-\xi^2)\norm{x}^2+\xi^2\beta_x^2\leq(1-\xi^2)\varrho^2+\frac{\xi^2}{4}=\frac{\Omega^2}{4}.
  \end{displaymath}
  Thus $\iota_x\kappa\leq\Omega/2$. Since $\Omega^2\leq4\varrho^2\leq3/2<2$, we have
  \begin{gather*}
    \ip{p_0-y}{t}=\ip{p_0}{t}+\ip{w}{t}-\iota_x\kappa
    \geq\ip{p_0}{t}+\frac{1}{\Omega}-\frac{\Omega}{2}>0,\\
    \ip{p_0-y}{n}=\ip{p_0}{n}+\iota_x\xi+\ip{w}{n}
    \geq\ip{p_0}{n}+\iota_x\xi\geq 0.
  \end{gather*}
  Since $p_0,y\in K$, we have
  \begin{displaymath}
    1\geq \norm{p_0-y}^2\geq \ip{p_0-y}{t}^2+\ip{p_0-y}{n}^2\geq \left(\ip{p_0}{t}+\frac{1}{\Omega}-\frac{\Omega}{2}\right)^2
    +\bigl(\ip{p_0}{n}+\iota_x\xi\bigr)^2.\qedhere
  \end{displaymath}
\end{proof}

We approximate three planar directions by equally spaced unit vectors $r_1,r_2,r_3$
and subdivide the triangle with vertices $2r_1,2r_2,2r_3$. In the sections
of \eqref{eq:equally-spaced-sections}, the vertices of each piece depend affinely
on $\zeta$, so an upper bound for a convex function need only be checked at those
vertices in the two end sections.

\begin{lemma}
  \label{lem:regular-directions}
  Let $E$ be a two-dimensional linear subspace of $\R^3$ and $t_1,t_2,t_3\in E$
  be cyclically ordered unit vectors that positively span $E$. Put
  $\theta_i=\angle(t_i,t_{i+1}),~\forall i\in[3]$, with indices taken modulo
  three. If $\Theta\in[2\pi/3,\pi)$ and $\max_{i\in[3]}\theta_i\leq\Theta$, then
  there are equally spaced unit vectors $r_1,r_2,r_3\in E$ such that
  \begin{displaymath}
    \angle(r_i,t_i)\leq\Theta-2\pi/3,\quad\forall i\in[3].
  \end{displaymath}
\end{lemma}

\begin{proof}
  Since $t_1,t_2,t_3$ positively span $E$, no closed semicircle contains them.
  Thus the consecutive angular gaps are $\theta_1,\theta_2,\theta_3$ and sum
  to $2\pi$. Put $\delta=\Theta-2\pi/3$. At least two of the gaps belong to
  $[2\pi/3-\delta,2\pi/3+\delta]$. Indeed, if two were less than
  $2\pi/3-\delta$, then
  \begin{displaymath}
    \theta_1+\theta_2+\theta_3<2\left(\frac{2\pi}{3}-\delta\right)+\Theta=2\pi-\delta\leq2\pi,
  \end{displaymath}
  a contradiction.

  By a cyclic relabeling, assume that $\theta_1,\theta_3\in
  [2\pi/3-\delta,2\pi/3+\delta]$. Orient the unit circle of $E$ in the order
  $t_1,t_2,t_3$. Put $r_1=t_1$ and rotate $r_1$ through $2\pi/3$ and $-2\pi/3$
  to obtain $r_2$ and $r_3$, respectively. Then $r_1,r_2,r_3$ are equally spaced
  and
  \begin{displaymath}
    \angle(r_2,t_2)=\lvert\theta_1-2\pi/3\rvert\leq\delta
    \quad\text{and}\quad
    \angle(r_3,t_3)=\lvert\theta_3-2\pi/3\rvert\leq\delta.\qedhere
  \end{displaymath}
\end{proof}

\begin{lemma}
  \label{lem:planar-partition}
  Let $E$ be a two-dimensional linear subspace of $\R^3$, $r_1,r_2,r_3\in E$ be
  equally spaced unit vectors, and $P=\conv\left\{2r_i\;\middle\vert\;i\in[3]\right\}$. For $\lambda\in[0,1]$ and
  distinct $i,j\in[3]$, put
  \begin{displaymath}
    c_{ij}(\lambda)=r_i+r_j+\lambda(r_i-r_j)
    \quad\text{and}\quad
    H_{ij}(\lambda)=\conv\{o,c_{ij}(\lambda),c_{ji}(\lambda)\}.
  \end{displaymath}
  For each $i\in[3]$, put
  \begin{displaymath}
    Q_i(\lambda)=\conv\left(\{o,2r_i\}\cup\left\{c_{ij}(\lambda)\;\middle\vert\;j\in[3]\setminus\{i\}\right\}\right).
  \end{displaymath}
  Then
  \begin{equation}
    \label{eq:split}
    P=\left( \bigcup_{i\in[3]}Q_i(\lambda) \right)\cup \left( \bigcup_{1\leq i<j\leq3}H_{ij}(\lambda) \right).
  \end{equation}
  Put $R(\lambda)=\sqrt{1+3\lambda^2}$ and
  $\phi_\lambda=\pi/3-\arctan(\sqrt{3}\lambda)$. For all distinct $i,j\in[3]$,
  we have
  \begin{equation}
    \label{eq:cut}
    \begin{gathered}
      \norm{c_{ij}(\lambda)}=R(\lambda),\quad \angle(c_{ij}(\lambda),r_i)=\phi_\lambda,\\
      R(\lambda)\cos\phi_\lambda=\frac{1+3\lambda}{2} \quad\text{and}\quad R(\lambda)\sin\phi_\lambda=\frac{\sqrt{3}(1-\lambda)}{2}.
    \end{gathered}
  \end{equation}
  For $\{i,j,k\}=[3]$ and $v\in H_{ij}(\lambda)\setminus\{o\}$, we have
  \begin{equation}
    \label{eq:middle-geometry}
    \norm{v}\leq R(\lambda)\quad\text{and}\quad\angle(v,-r_k)\leq\arctan(\sqrt{3}\lambda).
  \end{equation}
  Moreover $H_{ij}(0)\subseteq Q_i(0)$ holds for all distinct $i,j\in[3]$.
\end{lemma}

\begin{proof}
  Let $i,j\in[3]$ be distinct. We have
  \begin{displaymath}
    c_{ij}(\lambda)=\frac{1+\lambda}{2}(2r_i)+\frac{1-\lambda}{2}(2r_j)\in P.
  \end{displaymath}
  Since $o\in \relint P$, $Q_i(\lambda)$ and $H_{ij}(\lambda)$ are both subsets
  of $P$. Hence the right hand side of \eqref{eq:split} is a subset of $P$. 

  Moreover, $c_{ij}(\lambda)$ and $c_{ji}(\lambda)$ divide $[2r_i,2r_j]$
  into the three successive (possibly degenerate) segments
  $[2r_i,c_{ij}(\lambda)]$, $[c_{ij}(\lambda),c_{ji}(\lambda)]$, and
  $[c_{ji}(\lambda),2r_j]$. The convex hulls of these segments with $o$ lie in
  $Q_i(\lambda)$, $H_{ij}(\lambda)$, and $Q_j(\lambda)$, respectively. Thus
  \begin{displaymath}
    \conv\{o,2r_i,2r_j\}\subseteq Q_i(\lambda)\cup H_{ij}(\lambda)\cup Q_j(\lambda).
  \end{displaymath}
  Using the fact $o\in\relint P$ again, we have
  \begin{displaymath}
    P\subseteq \bigcup_{1\leq i<j\leq 3}\conv\{o,2r_i,2r_j\}.
  \end{displaymath}
  Thus $P$ is a subset of the right hand side of \eqref{eq:split}. Since
  $c_{ij}(0)=c_{ji}(0)$,
  \begin{displaymath}
    H_{ij}(0)=[o,c_{ij}(0)]\subseteq Q_i(0).
  \end{displaymath}

  Clearly,
  \begin{displaymath}
    c_{ij}(\lambda)=\frac{1+3\lambda}{2}r_i+(1-\lambda)(r_j+r_i/2),
  \end{displaymath}
  where the two summands are orthogonal. Moreover,
  \begin{displaymath}
    \norm{\frac{1+3\lambda}{2}r_i}=\frac{1+3\lambda}{2}
    \quad\text{and}\quad
    \norm{(1-\lambda)(r_j+r_i/2)}=\frac{\sqrt{3}(1-\lambda)}{2}.
  \end{displaymath}
  Hence $\norm{c_{ij}(\lambda)}=R(\lambda)$ and
  \begin{displaymath}
    \tan\angle(c_{ij}(\lambda),r_i)
    =\frac{\sqrt{3}(1-\lambda)}{1+3\lambda}
    =\tan\left(\frac{\pi}{3}-\arctan(\sqrt{3}\lambda)\right).
  \end{displaymath}
  Both angles lie in $[0,\pi/2)$, so $\angle(c_{ij}(\lambda),r_i)=\phi_\lambda$.
  The two component lengths give the sine and cosine identities in \eqref{eq:cut}.

  Suppose that $\{i,j,k\}=[3]$. For $\lambda>0$, the triangle $H_{ij}(\lambda)$
  has equal sides of length $R(\lambda)$. Its base has midpoint $-r_k$ and
  length $2\sqrt{3}\lambda$. The median from $o$ has length $1$ and bisects the
  angle at $o$, so each half of this angle is $\arctan(\sqrt{3}\lambda)$. This
  gives \eqref{eq:middle-geometry}. For $\lambda=0$, the same bounds follow from
  $H_{ij}(0)=[o,-r_k]$.
\end{proof}

\begin{lemma}
  \label{lem:affine-sections}
  Let $n\in\Sph^2$ and $V$ be a finite nonempty subset of $n^\perp$. Put
  $Q=\conv V$. Let $L:\R\to\R$ be an affine function that is nonnegative on a
  closed interval $[\zeta_-,\zeta_+]$. If $f:\R^3\to\R$ is convex, then
  \begin{equation}
    \label{eq:slab}
    \max_{z\in\bigcup_{\zeta\in[\zeta_-,\zeta_+]}(L(\zeta)Q+\zeta n)}f(z) =\max\left\{f(L(\zeta)v+\zeta n)\;\middle\vert\;\zeta\in\{\zeta_-,\zeta_+\}\text{ and }v\in V\right\}.
  \end{equation}
\end{lemma}

\begin{proof}
  Let $M$ denote the maximum on the right-hand side of \eqref{eq:slab}. Clearly,
  $M$ is not greater than the left-hand side of \eqref{eq:slab}.
  
  For each $v\in V$, the function $\zeta\mapsto f(L(\zeta)v+\zeta n)$ is
  convex since $L$ is affine. Its values at $\zeta_-$ and $\zeta_+$ are at
  most $M$, so $f(L(\zeta)v+\zeta n)\leq M$ for every
  $\zeta\in[\zeta_-,\zeta_+]$. Since
  \begin{displaymath}
    L(\zeta)Q+\zeta n=\conv\left\{L(\zeta)v+\zeta n\;\middle\vert\;v\in V\right\},
  \end{displaymath}
  the convexity of $f$ gives $f(z)\leq M$ for every $z\in L(\zeta)Q+\zeta n$. This proves \eqref{eq:slab}.
\end{proof}

\subsection{Three directions in a closed half-space}

\begin{lemma}
  \label{lem:upper-half}
  Assume that $\varrho^2\in[3/10,3/8]$. Let $n\in\Sph^2$, $\psi\in[0,\varrho^2/2]$,
  and $t_1,t_2,t_3\in\Sph^2\cap n^\perp$. Suppose that $K$ has contact points
  $p_1,p_2,p_3$ satisfying
  \begin{displaymath}
    p_i=\sqrt{\varrho^2-\psi^2}\,t_i+\psi n,\quad\forall i\in[3].
  \end{displaymath}
  If $r_1,r_2,r_3\in n^\perp$ are equally spaced unit vectors satisfying
  $\angle(r_i,-t_i)\leq\pi/6,~\forall i\in[3]$, then
  \begin{displaymath}
    \partial K\cap
    \left\{x\in\R^3\;\middle\vert\;\ip{x}{n}\geq0\right\}
    \subseteq\bigcup_{i\in[3]}\mathcal{I}_K(r_i-\epsilon n),
    \quad\forall\epsilon\in(\sqrt{4\varrho^2-1},3/4].
  \end{displaymath}
\end{lemma}

\begin{proof}
  Fix $\epsilon$ in the stated interval and let $D_\epsilon$, $P$, and $L$
  be as in Lemma~\ref{lem:equally-spaced}. Suppose that $x\in\partial K$
  satisfies $\ip{x}{n}\geq0$ and that none of the directions $r_i-\epsilon n$,
  $i\in[3]$, illuminates $x$.
  If $\iota_x=0$, then $N_K(x)=\{\widehat{x}\}$ by Lemma~\ref{lem:scalars},
  so $n$ also fails to illuminate $x$ by \eqref{eq:criterion}. This contradicts
  Lemma~\ref{lem:scalars}, since $D_\epsilon$ positively spans $\R^3$.

  Thus $\iota_x>0$. Put $\zeta=\ip{z_x}{n}=\ip{x}{n}/\iota_x\geq0$.
  By \eqref{eq:normalized-3}, $\ip{\epsilon n-r_i}{z_x}\leq L(0)$ for each
  $i\in[3]$. Since $\ip{-n}{z_x}=-\zeta\leq1$, we have $z_x\in Q_{D_\epsilon}^\circ$.
  Hence $0\leq\zeta\leq L(0)/\epsilon$ and $z_x\in L(\zeta)P+\zeta n$
  by \eqref{eq:equally-spaced-sections}.

  Since $L(0)=\sqrt{1+\epsilon^2}>2\varrho$ and
  $\epsilon/\varrho>\sqrt{4-1/\varrho^2}\geq\sqrt{2/3}>4/5$, we have
  $L(1)=1/(L(0)+\epsilon)<5/(14\varrho)$. As $P\subseteq B(o,2)\cap n^\perp$,
  every $z\in L(1)P+n$ satisfies
  \begin{displaymath}
    \varrho^2\norm{z}^2
    \leq\varrho^2+4\varrho^2 L(1)^2
    <\frac{3}{8}+\frac{25}{49}=\frac{347}{392}<1.
  \end{displaymath}

  Suppose first that $0\leq\zeta\leq1$. By \eqref{eq:split} and the inclusion
  $H_{ij}(0)\subseteq Q_i(0)$ in Lemma~\ref{lem:planar-partition}, we have
  $P=\bigcup_{i\in[3]}Q_i(0)$. Choose $i\in[3]$ such that $z_x\in
  L(\zeta)Q_i(0)+\zeta n$. Since $r_i\in n^\perp$ and $\angle(r_i,-t_i)\leq\pi/6$,
  \begin{displaymath}
    \ip{r_i}{-\widehat{p_i}}=\sqrt{1-\psi^2/\varrho^2}\,\ip{r_i}{-t_i}
    \geq\sqrt{1-\psi^2/\varrho^2}\cos(\pi/6)>0.
  \end{displaymath}
  Using $\psi^2/\varrho^2\leq\varrho^2/4\leq3/32$ and $L(0)\leq5/4$, we obtain
  \begin{displaymath}
    \begin{aligned}
      \varrho^2 d^2(2L(0)r_i,\pos\{-p_i\})
      &=4\varrho^2 L(0)^2\bigl(1-\ip{r_i}{\widehat{p_i}}^2\bigr)\\
      &\leq4\varrho^2 L(0)^2\left(\frac14+\frac{\psi^2}{\varrho^2}\right)
      \leq\frac{825}{1024}<1.
    \end{aligned}
  \end{displaymath}
  The remaining vertices of $L(0)Q_i(0)$ are $o$ and $L(0)c_{ij}(0)$ for
  $j\in[3]\setminus\{i\}$. By \eqref{eq:cut}, each such vertex $z$ satisfies
  $\varrho^2 d^2(z,\pos\{-p_i\})\leq\varrho^2\norm{z}^2\leq\varrho^2 L(0)^2\leq75/128<1$.
  For every $z\in L(1)P+n$, we have $d^2(z,\pos\{-p_i\})\leq\norm{z}^2<1/\varrho^2$. Applying
  Lemma~\ref{lem:affine-sections} on $[0,1]$ with $Q=Q_i(0)$ to the convex
  function $z\mapsto d^2(z,\pos\{-p_i\})$ gives
  $d^2(z_x,\pos\{-p_i\})<1/\varrho^2$, contrary to \eqref{eq:normalized-2}.

  It remains to consider $1<\zeta\leq L(0)/\epsilon$. For every
  $z\in L(1)P+n$, we have $\norm{z}^2<1/\varrho^2<\norm{z_x}^2$
  by the estimate above and \eqref{eq:normalized-1}, since $\sigma_x>0$.
  At the other endpoint, $L(L(0)/\epsilon)=0$, and \eqref{eq:radial} gives
  \begin{displaymath}
    \norm{\frac{L(0)}{\epsilon}n}^2
    =1+\epsilon^{-2}<1+\frac{1}{4\varrho^2-1}\leq\norm{z_x}^2.
  \end{displaymath}
  Lemma~\ref{lem:affine-sections}, applied to $z\mapsto\norm{z}^2$ on
  $[1,L(0)/\epsilon]$ with $Q=P$, now gives $\norm{z}^2<\norm{z_x}^2$
  for every $z\in L(\zeta)P+\zeta n$, contrary to $z_x\in L(\zeta)P+\zeta n$.
\end{proof}

\subsection{The finite comparisons}
\label{sec:finite-comparisons}

We use the notation of Lemma~\ref{lem:equally-spaced}.
By \eqref{eq:equally-spaced-sections}, we have
$Q_{D_\epsilon}^\circ\cap(n^\perp-\xi n)=L(-\xi)P-\xi n$ for each $\xi\in[0,1]$.
Each row of Table~\ref{tab:regular} specifies intervals
$[\tau_-,\tau_+]$ and $[\xi_-,\xi_+]$ for $\varrho^2$ and $\xi$, respectively, and
a value of $\lambda$ for the partition in \eqref{eq:split}. An asterisk in the
third column allows all admissible values of $\psi$. Blank entries in the first
three columns repeat the values in the preceding row. All decimals in the table are exact.
We prove Lemma~\ref{lem:finite-comparisons} in Section~\ref{sec:arithmetic}.

For $\nu\in[111/400,1/3]$, put $\delta(\nu)=2\arcsin(1/(2\sqrt{\nu}))-2\pi/3$.
The function $\delta$ is decreasing and $\delta(1/3)=0$. Since
\begin{displaymath}
  \frac{111}{400}>2-\sqrt{3}
  =\frac{1}{4\sin^2(5\pi/12)},
\end{displaymath}
we have $0\leq\delta(\nu)<\pi/6,~\forall \nu\in[111/400,1/3]$.

For each row, put
\begin{displaymath}
  \psi_-=\sqrt{\max\{0,\tau_- - 1/3\}},\quad \upsilon_0=\tau_- - \frac{\tau_-^2}{4},\quad\text{and}\quad
  \eta_+=\frac{\sqrt{\tau_+}}{2}.
\end{displaymath}
In a row requiring $\psi\leq1/10$, the respective values for $\upsilon_0$ and $\eta_+$ are
\begin{displaymath}
  \max\left\{\tau_- - \frac{\tau_-^2}{4},\tau_- - \frac{1}{100}\right\}
  \quad\text{and}\quad
  \min\left\{\frac{\sqrt{\tau_+}}{2},\frac{1}{10\sqrt{\tau_-}}\right\}.
\end{displaymath}
In a row requiring $\psi\geq1/10$, replace $\psi_-$ by $\max\{\psi_-,1/10\}$.
In every row, put $\eta_-=\psi_-/\sqrt{\tau_+}$ and
\begin{displaymath}
  \ell_-(\xi)=2\sqrt{\tau_-}+\sqrt{4\tau_- - 1}\,\xi
  \quad\text{and}\quad
  \ell_+(\xi)=2\sqrt{\tau_+}+\sqrt{4\tau_+ - 1}\,\xi+\frac{1}{500}.
\end{displaymath}

In every row, $111/400\leq\upsilon_0\leq1/3$. For $\omega\in[0,1]$, define
\begin{equation}
  \label{eq:planar-components}
  \begin{aligned}
    X(\omega)&=\frac{1+3\omega}{2}\cos\delta(\upsilon_0)-\frac{\sqrt{3}(1-\omega)}{2}\sin\delta(\upsilon_0),\\
    Y(\omega)&=\frac{1+3\omega}{2}\sin\delta(\upsilon_0)+\frac{\sqrt{3}(1-\omega)}{2}\cos\delta(\upsilon_0).
  \end{aligned}
\end{equation}
By \eqref{eq:cut},
\begin{displaymath}
  X(\omega)=R(\omega)\cos(\phi_\omega+\delta(\upsilon_0))\quad\text{and}\quad Y(\omega)=R(\omega)\sin(\phi_\omega+\delta(\upsilon_0)).
\end{displaymath}
For the distance estimates at the nonaxial vertices of $L(-\xi)Q_i(\lambda)-\xi n$,
put
\begin{equation}
  \label{eq:vertex-bound}
  V(\omega,\xi)=\tau_+\left((\ell_+(\xi)Y(\omega))^2+
    \max\left\{\begin{aligned}
      &0,\ \eta_+\ell_+(\xi)R(\omega)-\xi\sqrt{1-\eta_+^2},\\
      &\xi\sqrt{1-\eta_-^2}-\eta_-\ell_-(\xi)X(\omega)
    \end{aligned}\right\}^2\right).
\end{equation}

For each row with $\lambda>0$, put
\begin{equation}
  \label{eq:middle-D}
  \Delta_+=R(\lambda)^2\ell_+(\xi_+)^2+\xi_+^2 \quad\text{and}\quad \Delta_-=\frac{4\tau_+}{4\tau_+ - 1}.
\end{equation}
For each row with a numerical entry in the last column, put
\begin{equation}
  \label{eq:middle-constants}
  \mu=\frac{\cos\delta(\upsilon_0)-\sqrt{3}\lambda\sin\delta(\upsilon_0)}{R(\lambda)}
  \quad\text{and}\quad \Omega_+=\sqrt{1+(4\tau_+ - 1)(1-\xi_-^2)}.
\end{equation}
Since $0\leq\arctan(\sqrt{3}\lambda)\leq\pi/3$ and
$0\leq\delta(\upsilon_0)<\pi/6$, we have
$\mu=\cos(\arctan(\sqrt{3}\lambda)+\delta(\upsilon_0))>0$.
In each such row, $\tau_+\geq0.33$ and $\xi_+\geq0.85$. Hence
$\ell_+(\xi_+)>2(0.57)+0.56(0.85)>1.6$. Since $R(\lambda)\geq1$ and
$\tau_+<1$, \eqref{eq:middle-D} gives
\begin{displaymath}
  \Delta_+>\tau_+\Delta_+>0.33(1.6^2+0.85^2)>1.
\end{displaymath}
Thus both radicands in the denominator below are positive. Put
\begin{equation}
  \label{eq:middle-G}
  G=\left(\sqrt{\upsilon_0}\mu+\frac{1}{\Omega_+}-\frac{\Omega_+}{2}\right)^2
  +\left(\psi_-+\frac{\xi_-(1-\tau_+)}{\sqrt{\Delta_+-1}+\sqrt{\tau_+\Delta_+-1}}\right)^2.
\end{equation}
Since $\xi_->0$ and $\tau_+<1$ in each such row, we have $G>0$.

\begin{table}[!htbp]
  \centering \footnotesize \renewcommand{\arraystretch}{1.0}
  \caption{The last three columns give upper bounds for the indicated quantities.
    The maximum of $V(\omega,\xi)$ is taken over
    $(\omega,\xi)\in\{\lambda,1\}\times\{\xi_-,\xi_+\}$.
    A dash means that the comparison is not needed.}\label{tab:regular}
  \begin{tabular}{@{}cccrrrrrr@{}}
    \toprule
    $\tau_-$ & $\tau_+$ & restriction on $\psi$ & $100\xi_-$ & $100\xi_+$ & $100\lambda$ &
    $10^5\max V$ & $10^5\Delta_+/\Delta_-$ & $10^5/G$\\
    \midrule
    0.30 & 0.31 & $*$ & 0 & 100 & 43 & 96632 & 96914 & --\\
    \addlinespace[1pt]
    0.31 & 0.32 & $*$ & 0 & 100 & 31 & 99297 & 99769 & --\\
    \addlinespace[1pt]
    0.32 & 0.33 & $\psi\leq1/10$ & 0 & 90 & 14 & 90020 & 90370 & --\\
     &  &  & 90 & 100 & 15 & 99620 & -- & 99333\\
    \addlinespace[1pt]
    0.32 & 0.33 & $\psi\geq1/10$ & 0 & 95 & 15 & 95361 & 95644 & --\\
     &  &  & 95 & 100 & 17 & 98251 & -- & 97777\\
    \addlinespace[1pt]
    0.33 & 0.34 & $\psi\leq1/10$ & 0 & 85 & 6 & 94623 & 94480 & --\\
     &  &  & 85 & 90 & 9 & 96341 & -- & 97572\\
     &  &  & 90 & 100 & 17 & 97439 & -- & 98536\\
    \addlinespace[1pt]
    0.33 & 0.34 & $\psi\geq1/10$ & 0 & 85 & 8 & 94199 & 95107 & --\\
     &  &  & 85 & 90 & 9 & 98064 & -- & 97726\\
     &  &  & 90 & 100 & 16 & 99456 & -- & 99568\\
    \addlinespace[1pt]
    0.34 & 0.345 & $*$ & 0 & 85 & 4 & 98951 & 99924 & --\\
     &  &  & 85 & 90 & 9 & 97311 & -- & 97133\\
     &  &  & 90 & 100 & 16 & 97914 & -- & 97982\\
    \addlinespace[1pt]
    0.345 & 0.35 & $*$ & 0 & 80 & 0 & 98729 & -- & --\\
     &  &  & 80 & 85 & 5 & 96349 & -- & 97599\\
     &  &  & 85 & 100 & 13 & 99304 & -- & 98817\\
    \addlinespace[1pt]
    0.35 & 0.355 & $*$ & 0 & 80 & 0 & 98473 & -- & --\\
     &  &  & 80 & 85 & 5 & 95327 & -- & 96492\\
     &  &  & 85 & 100 & 13 & 96772 & -- & 97133\\
    \addlinespace[1pt]
    0.355 & 0.36 & $*$ & 0 & 80 & 0 & 98246 & -- & --\\
     &  &  & 80 & 100 & 11 & 98279 & -- & 99743\\
    \addlinespace[1pt]
    0.36 & 0.36701 & $*$ & 0 & 80 & 0 & 99400 & -- & --\\
     &  &  & 80 & 100 & 11 & 97726 & -- & 99135\\
    \bottomrule
  \end{tabular}
\end{table}

\begin{lemma}
  \label{lem:finite-comparisons}
  Let $\varrho>0$ and suppose that
  \begin{displaymath}
    \frac{3}{10}\leq\varrho^2\leq2-\frac{2\sqrt{6}}{3},\quad
    0\leq\psi\leq\frac{\varrho^2}{2},\quad
    \varrho^2-\psi^2\leq\frac{1}{3},\quad\text{and}\quad 0\leq\xi\leq1.
  \end{displaymath}
  Put $\upsilon=\varrho^2-\psi^2$, $\eta=\psi/\varrho$, and $\alpha=\sqrt{\upsilon}/\varrho$.
  There is a row of Table~\ref{tab:regular} for which $\varrho^2\in[\tau_-,\tau_+]$,
  $\xi\in[\xi_-,\xi_+]$, and $\psi$ satisfies the restriction in the third column.
  For $\epsilon\in(\sqrt{4\varrho^2-1},\sqrt{4\varrho^2-1}+1/1000]$, let
  $L:\R\to\R$ be given by $L(\zeta)=\sqrt{1+\epsilon^2}-\epsilon\zeta$.
  For every such row, we have
  \begin{equation}
    \label{eq:row-constants}
    \begin{gathered}
      \psi\geq\psi_-,\quad \upsilon\geq\upsilon_0,\quad
      \eta_-\leq\eta\leq\eta_+,\quad
      \sqrt{1-\eta_+^2}\leq\alpha\leq\sqrt{1-\eta_-^2},\\
      \ell_-(\xi')\leq L(-\xi')\leq\ell_+(\xi'),\quad\forall \xi'\in[\xi_-,\xi_+],\\
      \text{and}\quad \delta(\upsilon)\leq\delta(\upsilon_0).
    \end{gathered}
  \end{equation}
  In every row of Table~\ref{tab:regular}, $V(\omega,\xi')<1$ for all
  $(\omega,\xi')\in\{\lambda,1\}\times\{\xi_-,\xi_+\}$.
  In rows giving a bound on $\Delta_+/\Delta_-$, we have $\Delta_+<\Delta_-$.
  In rows giving a bound on $1/G$, we have $\mu>0$ and $G>1$.
\end{lemma}

\FloatBarrier
\subsection{The remaining upper endpoints}

Under the following additional assumptions, the three directions in
Lemma~\ref{lem:upper-half} also illuminate the upper endpoints $x$ with
$\ip{x}{n}<0$.

\begin{lemma}
  \label{lem:lower-half}
  Assume that $\varrho^2\in[3/10,2-2\sqrt{6}/3]$. Let $n\in\Sph^2$,
  $\psi\in[0,\varrho^2/2]$, and $t_1,t_2,t_3\in\Sph^2\cap n^\perp$.
  Put $\upsilon=\varrho^2-\psi^2$ and assume that $\upsilon\in[111/400,1/3]$.
  Suppose that $p_i=\sqrt{\upsilon}\,t_i+\psi n$ is a contact point of $K$
  for each $i\in[3]$.
  Let $r_1,r_2,r_3\in n^\perp$ be equally spaced unit vectors satisfying
  \begin{equation}
    \label{eq:regular-angle}
    \angle(r_i,-t_i)\leq\delta(\upsilon),\quad\forall i\in[3].
  \end{equation}
  Then for every $\epsilon\in(\sqrt{4\varrho^2-1},\sqrt{4\varrho^2-1}+1/1000]$,
  we have
  \begin{displaymath}
    \left\{x\in\partial K\setminus\mathcal{I}_K(n)\;\middle\vert\;\ip{x}{n}<0\right\}
    \subseteq\bigcup_{i\in[3]}\mathcal{I}_K(r_i-\epsilon n).
  \end{displaymath}
\end{lemma}

\begin{proof}
  Fix $\epsilon$ in the stated interval and let $D_\epsilon$, $P$, and $L$
  be as in Lemma~\ref{lem:equally-spaced}. Then $D_\epsilon$ positively spans $\R^3$.

  Suppose that $x$ is an upper endpoint with $\ip{x}{n}<0$ and that none
  of the directions $r_i-\epsilon n$, $i\in[3]$, illuminates $x$. Since
  $x\notin\mathcal{I}_K(n)$, no direction in $D_\epsilon$ illuminates $x$.
  Hence $\iota_x>0$ by Lemma~\ref{lem:scalars}. Applying
  \eqref{eq:normalized-3} with $q=-v$ for each
  $v\in D_\epsilon$ and using \eqref{eq:radial} and \eqref{eq:normalized-2},
  we obtain
  \begin{equation}
    \label{eq:regular-necessary}
    z_x\in Q_{D_\epsilon}^\circ,\quad
    \norm{z_x}^2\geq\frac{4\varrho^2}{4\varrho^2-1},\quad\text{and}\quad
    d^2(z_x,\pos\{-p_i\})\geq\frac{1}{\varrho^2},\quad\forall i\in[3].
  \end{equation}
  Put $\xi=-\ip{z_x}{n}=-\ip{x}{n}/\iota_x>0$. By \eqref{eq:equally-spaced-sections},
  $\xi\leq1$ and $z_x\in L(-\xi)P-\xi n$.

  By Lemma~\ref{lem:finite-comparisons}, there is a row of
  Table~\ref{tab:regular} for which $\varrho^2\in[\tau_-,\tau_+]$,
  $\xi\in[\xi_-,\xi_+]$, and $\psi$ satisfies the restriction in the third column.
  Fix such a row and use its value of $\lambda$ in the partition \eqref{eq:split}.

  Fix $i\in[3]$ and $\xi'\in\{\xi_-,\xi_+\}$. We estimate the distance from
  each vertex of $L(-\xi')Q_i(\lambda)-\xi'n$ to $\pos\{-p_i\}$. At $-\xi'n$,
  \begin{displaymath}
    \varrho^2 d^2(-\xi'n,\pos\{-p_i\})\leq\varrho^2(\xi')^2\leq\varrho^2<1.
  \end{displaymath}
  Since $c_{ij}(1)=2r_i$, each remaining vertex has the form $v-\xi'n$ with
  $v=L(-\xi')c_{ij}(\omega)$ for some $j\in[3]\setminus\{i\}$ and
  $\omega\in\{\lambda,1\}$. By \eqref{eq:cut}, \eqref{eq:regular-angle},
  and \eqref{eq:row-constants},
  \begin{displaymath}
    \norm{v}=L(-\xi')R(\omega)\quad\text{and}\quad
    \angle(v,-t_i)\leq\phi_\omega+\delta(\upsilon_0)<\pi/2.
  \end{displaymath}
  Put $\eta=\psi/\varrho$ and $\alpha=\sqrt{1-\eta^2}$. Then
  $\widehat{p_i}=\alpha t_i+\eta n$ and
  $\ip{v-\xi'n}{-\widehat{p_i}}=\alpha\ip{v}{-t_i}+\eta\xi'>0$.
  Thus the orthogonal projection of $v-\xi'n$ onto $\lin\{p_i\}$ lies on
  $\pos\{-p_i\}$. Using $\alpha^2+\eta^2=1$, we obtain
  \begin{displaymath}
    \begin{aligned}
      d^2(v-\xi'n,\pos\{-p_i\})
      &=\norm{v}^2+(\xi')^2-\bigl(\alpha\ip{v}{-t_i}+\eta\xi'\bigr)^2\\
      &=d^2(v,\lin\{t_i\})+\bigl(\eta\ip{v}{-t_i}-\alpha\xi'\bigr)^2.
    \end{aligned}
  \end{displaymath}
  The bounds on $\norm{v}$ and $\angle(v,-t_i)$ together with
  \eqref{eq:row-constants} and \eqref{eq:planar-components} give
  \begin{gather*}
    d(v,\lin\{t_i\})\leq\ell_+(\xi')Y(\omega),\\
    \ell_-(\xi')X(\omega)\leq\ip{v}{-t_i}\leq\ell_+(\xi')R(\omega).
  \end{gather*}
  Hence
  \begin{displaymath}
    \begin{aligned}
      \eta_-\ell_-(\xi')X(\omega)-\sqrt{1-\eta_-^2}\,\xi'
      &\leq\eta\ip{v}{-t_i}-\alpha\xi'\\
      &\leq\eta_+\ell_+(\xi')R(\omega)-\sqrt{1-\eta_+^2}\,\xi'.
    \end{aligned}
  \end{displaymath}
  By \eqref{eq:vertex-bound} and Lemma~\ref{lem:finite-comparisons},
  \begin{displaymath}
    \varrho^2 d^2(v-\xi'n,\pos\{-p_i\})\leq V(\omega,\xi')<1.
  \end{displaymath}
  Applying Lemma~\ref{lem:affine-sections} on $[-\xi_+,-\xi_-]$ with
  $Q=Q_i(\lambda)$ to the convex function $z\mapsto d^2(z,\pos\{-p_i\})$ gives
  \begin{equation}
    \label{eq:corner-elimination}
    \bigcup_{\xi'\in[\xi_-,\xi_+]}(L(-\xi')Q_i(\lambda)-\xi'n)\subseteq\left\{z\in\R^3\;\middle\vert\;\varrho^2 d^2(z,\pos\{-p_i\})<1\right\}.
  \end{equation}
  Since $\xi\in[\xi_-,\xi_+]$, it follows from \eqref{eq:regular-necessary}
  and \eqref{eq:corner-elimination} that
  $z_x\notin L(-\xi)Q_i(\lambda)-\xi n$ for every $i\in[3]$.

  Since $z_x\in L(-\xi)P-\xi n$, \eqref{eq:split} gives
  $z_x=L(-\xi)v-\xi n$ for some $v\in H_{ij}(\lambda)$ with $1\leq i<j\leq3$.
  If $\lambda=0$, then $H_{ij}(0)\subseteq Q_i(0)$, a contradiction. Thus
  $\lambda>0$. Also $v\ne o$, since \eqref{eq:regular-necessary} gives
  $\norm{z_x}^2>1\geq\xi^2$. Since $\varrho^2\leq\tau_+$, it follows from
  \eqref{eq:regular-necessary}, \eqref{eq:middle-geometry},
  \eqref{eq:row-constants}, and \eqref{eq:middle-D} that
  \begin{displaymath}
    \Delta_-=\frac{4\tau_+}{4\tau_+-1}\leq\frac{4\varrho^2}{4\varrho^2-1}
    \leq\norm{z_x}^2\leq R(\lambda)^2\ell_+(\xi_+)^2+\xi_+^2=\Delta_+.
  \end{displaymath}
  This excludes every row with an upper bound for $\Delta_+/\Delta_-$,
  since Lemma~\ref{lem:finite-comparisons} gives $\Delta_+<\Delta_-$ in each such row.

  The row therefore gives an upper bound for $1/G$. Let $\{k\}=[3]\setminus\{i,j\}$. By
  \eqref{eq:middle-geometry}, \eqref{eq:regular-angle}, and
  $\delta(\upsilon)\leq\delta(\upsilon_0)$, we have
  \begin{displaymath}
    \angle(v,t_k)\leq\angle(v,-r_k)+\angle(-r_k,t_k)
    \leq\arctan(\sqrt{3}\lambda)+\delta(\upsilon_0).
  \end{displaymath}
  By \eqref{eq:middle-constants}, $\ip{t_k}{\widehat{v}}\geq\mu>0$. Hence
  \begin{displaymath}
    \ip{p_k}{n}=\psi\geq\psi_-\quad\text{and}\quad \ip{p_k}{\widehat{v}}=\sqrt{\upsilon}\ip{t_k}{\widehat{v}}\geq\sqrt{\upsilon_0}\mu>0.
  \end{displaymath}
  We have $z_x=L(-\xi)\norm{v}\widehat{v}-\xi n$ with $L(-\xi)\norm{v}>0$.
  Since $x\notin\mathcal{I}_K(n)$, Lemma~\ref{lem:two-components} applies with
  $t=\widehat{v}$ and $p_0=p_k$. Since $\varrho^2\leq\tau_+$ and $\xi\geq\xi_-$, we have
  $\Omega\leq\Omega_+$ and $\Omega_+^2\leq4\tau_+<2$. Using $\norm{z_x}^2\leq\Delta_+$
  in \eqref{eq:iota-from-delta}, we obtain
  \begin{displaymath}
    \frac{1}{\Omega}-\frac{\Omega}{2}
    \geq\frac{1}{\Omega_+}-\frac{\Omega_+}{2}>0
    \quad\text{and}\quad
    \iota_x\geq\frac{1-\tau_+}{\sqrt{\Delta_+-1}+\sqrt{\tau_+\Delta_+-1}}.
  \end{displaymath}
  Substituting these lower bounds and $\xi\geq\xi_-$ into \eqref{eq:two-components}
  gives $G\leq1$ by \eqref{eq:middle-G}.
  This contradicts $G>1$ in Lemma~\ref{lem:finite-comparisons}.
\end{proof}

\subsection{Illumination by four directions}
\label{sec:four-directions}

\begin{proposition}
  \label{prop:regularplane}
  Suppose that $\varrho^2\in[3/10, 2-2\sqrt{6}/3]$. Let $p_1,p_2,p_3$ be
  distinct contact points of $K$ and suppose that $n\in\Sph^2$ and
  $\psi\in[0,\varrho^2/2]$ satisfy
  \begin{displaymath}
    \ip{p_i}{n}=\psi,\quad\forall i\in[3]\quad\text{and}\quad
    o\in\relint\conv\left\{p_i-\psi n\;\middle\vert\;i\in[3]\right\}.
  \end{displaymath}
  Then there are equally spaced unit vectors $r_1,r_2,r_3\in n^\perp$,
  depending only on the triple $(p_1,p_2,p_3)$ and $n$, such that
  \begin{displaymath}
    \partial K=\mathcal{I}_K(n)\cup \bigcup_{i\in[3]}\mathcal{I}_K(r_i-\epsilon n),
    \quad\forall\epsilon\in\left(\sqrt{4\varrho^2-1},\sqrt{4\varrho^2-1}+1/1000\right].
  \end{displaymath}
\end{proposition}

\begin{proof}
  Put $\upsilon=\varrho^2-\psi^2$. Since $0\leq\psi\leq\varrho^2/2$, we have
  $\upsilon\geq\varrho^2-\varrho^4/4\geq111/400>1/4$.
  The vectors $t_i=(p_i-\psi n)/\sqrt{\upsilon}$, $i\in[3]$, are distinct
  unit vectors in $n^\perp$. Since a line meets the unit circle in at most
  two points, their affine hull is $n^\perp$. Scaling by $1/\sqrt{\upsilon}$
  gives $o\in\relint\conv\{t_1,t_2,t_3\}$ by hypothesis. Thus
  $-t_1,-t_2,-t_3$ positively span $n^\perp$.

  Label $-t_1,-t_2,-t_3$ in cyclic order. Their consecutive angles are
  less than $\pi$ and sum to $2\pi$. Since
  $\sqrt{\upsilon}\norm{t_i-t_j}=\norm{p_i-p_j}\leq1$ for distinct $i,j\in[3]$,
  the largest of these angles lies in
  $[2\pi/3,2\arcsin(1/(2\sqrt{\upsilon}))]$. Hence $\upsilon\leq1/3$.
  By Section~\ref{sec:finite-comparisons}, $0\leq\delta(\upsilon)<\pi/6$.
  Lemma~\ref{lem:regular-directions} with
  $\Theta=2\arcsin(1/(2\sqrt{\upsilon}))=2\pi/3+\delta(\upsilon)$
  gives equally spaced unit vectors $r_1,r_2,r_3\in n^\perp$ satisfying
  \eqref{eq:regular-angle}. Since $\varrho=\norm{p_1}$ and $\psi=\ip{p_1}{n}$,
  this choice depends only on $(p_1,p_2,p_3)$ and $n$.

  Fix $\epsilon$ in the stated interval. Since $\varrho^2\leq3/8$, we have
  $\epsilon\leq1/\sqrt{2}+1/1000<3/4$. By \eqref{eq:regular-angle} and
  Lemma~\ref{lem:upper-half}, the directions $r_i-\epsilon n$, $i\in[3]$,
  illuminate every upper endpoint $x$ with $\ip{x}{n}\geq0$. By
  Lemma~\ref{lem:lower-half}, the same three directions illuminate every
  upper endpoint $x$ with $\ip{x}{n}<0$. The direction $n$ illuminates
  all lower endpoints.
\end{proof}

\subsection{Common illuminating directions}

\begin{proof}[Proof of Theorem~\ref{thm:common}]
  We may assume that $\mathcal{C}(\varrho,S)$ is nonempty. Choose a finite subset
  $S_0=\{p_1,\ldots,p_k\}$ of $S$ of least cardinality with $o\in\conv S_0$.
  Then $S_0$ is minimally dependent. Since $o\notin S$, we have $k\geq2$,
  and Carath\'eodory's theorem \cite[Theorem~1.1.4]{Schneider2014} gives $k\leq4$.
  Fix $c\in\R^3$.
  Since $o\in\conv S_0$, we have $\min_{i\in[k]}\ip{p_i}{c}\leq0$.
  Since $\norm{p_i}=\varrho,~\forall i\in[k]$, we have
  \begin{displaymath}
    \max_{i\in[k]}\norm{p_i-c}^2
    =\varrho^2+\norm{c}^2-2\min_{i\in[k]}\ip{p_i}{c}
    \geq\varrho^2+\norm{c}^2\geq \varrho^2.
  \end{displaymath}
  Hence $B(o,\varrho)$ is the smallest enclosing ball of every
  $K\in\mathcal{C}(\varrho,S)$, and the points of $S_0$ are common contact
  points. If $\varrho=1/2$, then \eqref{eq:sandwich} gives
  $K=B(o,1/2)$ for every $K\in\mathcal{C}(\varrho,S)$, and four directions
  suffice to illuminate this ball.

  Suppose that $\varrho>1/2$ and $\varrho^2<(1+\sqrt{2})/8$.
  Put $n=\widehat{p_1}$ and fix three equally spaced unit vectors
  $r_1,r_2,r_3\in n^\perp$. By Proposition~\ref{prop:onecontact}, the
  directions $-n$ and $r_i+(\varrho-1/(4\varrho))n$, $i\in[3]$, illuminate
  every $K\in\mathcal{C}(\varrho,S)$.

  Suppose now that $\varrho^2\geq(1+\sqrt{2})/8$. Apply the construction in
  Section~\ref{sec:notations} to $S_0$, fixing the labeling and $n$ for the
  whole family. If $\varrho^2>2-2\sqrt{6}/3$, then $k=4$ and the outer facet
  normals of $T$ illuminate every $K\in\mathcal{C}(\varrho,S)$ by
  Corollary~\ref{cor:large}. If $4\eta^2>\varrho^2$, then $\eta>0$, so
  $k=4$ and Proposition~\ref{prop:facets} gives the same four directions.

  It remains to consider the case
  \begin{displaymath}
    \frac{1+\sqrt{2}}{8}\leq\varrho^2\leq2-\frac{2\sqrt{6}}{3}
    \quad\text{and}\quad 4\eta^2\leq\varrho^2.
  \end{displaymath}
  Put $\psi=\varrho\eta$. Then $0\leq\psi\leq\varrho^2/2$. By
  \eqref{eq:decomposition}, we have
  \begin{displaymath}
    \ip{p_i}{n}=\psi\quad\text{and}\quad
    p_i-\psi n=\varrho\sqrt{1-\eta^2}\,t_i,\quad\forall i\in[3].
  \end{displaymath}
  Since $\varrho\sqrt{1-\eta^2}>0$ and $\{t_i\mid i\in[3]\}$ is minimally
  dependent, we have
  \begin{displaymath}
    o\in\relint\conv\left\{p_i-\psi n\;\middle\vert\;i\in[3]\right\}.
  \end{displaymath}
  Since $(1+\sqrt{2})/8>3/10$, we may apply Proposition~\ref{prop:regularplane}
  with $\epsilon=\sqrt{4\varrho^2-1}+1/1000$. The vectors $r_1,r_2,r_3$ depend
  only on $(p_1,p_2,p_3)$ and $n$. Hence the directions $n$ and $r_i-\epsilon n$,
  $i\in[3]$, illuminate every $K\in\mathcal{C}(\varrho,S)$.
\end{proof}

\section{Verification of the finite comparisons}
\label{sec:arithmetic}

\begin{proof}[Proof of Lemma~\ref{lem:finite-comparisons}]
  The intervals $[\tau_-,\tau_+]$ in Table~\ref{tab:regular} cover
  $[3/10,36701/100000]$, and
  \begin{displaymath}
    2-\frac{2\sqrt{6}}{3}<\frac{36701}{100000}<\frac{3}{8}.
  \end{displaymath}
  For each $[\tau_-,\tau_+]$, the third column either allows all admissible
  values of $\psi$ or covers both $\psi\leq1/10$ and $\psi\geq1/10$.
  For each of these entries in the third column,
  the corresponding intervals $[\xi_-,\xi_+]$ cover $[0,1]$. Hence there is
  a row satisfying all three conditions.

  Fix such a row. We have $\psi^2=\varrho^2-\upsilon\geq\tau_- - 1/3$.
  Since $\psi\geq0$, it follows that $\psi\geq\sqrt{\max\{0,\tau_- - 1/3\}}$.
  Since $\psi\leq\varrho^2/2$ and
  $\chi\mapsto\chi-\chi^2/4$ is increasing on $[\tau_-,\tau_+]$, we have
  \begin{displaymath}
    \upsilon\geq\varrho^2-\frac{\varrho^4}{4}\geq\tau_- - \frac{\tau_-^2}{4}
    \quad\text{and}\quad \eta\leq\frac{\sqrt{\tau_+}}{2}.
  \end{displaymath}
  In rows requiring $\psi\leq1/10$, we also have $\upsilon\geq\tau_- - 1/100$
  and $\eta\leq1/(10\sqrt{\tau_-})$. Taking the additional lower bound $1/10$
  for $\psi$ in the rows requiring $\psi\geq1/10$, we obtain
  $\psi\geq\psi_-$, $\upsilon\geq\upsilon_0$, and $\eta\leq\eta_+$ in every such row.
  The other bounds for $\eta$ and $\alpha$ follow from
  $\eta=\psi/\varrho\geq\psi_-/\sqrt{\tau_+}=\eta_-$ and $\alpha=\sqrt{1-\eta^2}$.
  Since $111/400\leq\upsilon_0\leq\upsilon\leq1/3$ and
  $\nu\mapsto\delta(\nu)$ is decreasing on $[111/400,1/3]$, we have
  $\delta(\upsilon)\leq\delta(\upsilon_0)$. Since $\chi\mapsto\sqrt{1+\chi^2}$
  is increasing and $1$-Lipschitz on $[0,\infty)$, the bounds on $\epsilon$ give
  \begin{displaymath}
    0\leq L(-\xi')-\left(2\varrho+\sqrt{4\varrho^2-1}\,\xi'\right)
    \leq\frac{1+\xi'}{1000}\leq\frac{1}{500},
    \quad\forall \xi'\in[\xi_-,\xi_+].
  \end{displaymath}
  Since $\tau_-\leq\varrho^2\leq\tau_+$, the definitions of $\ell_-$ and $\ell_+$
  give $\ell_-(\xi')\leq L(-\xi')\leq\ell_+(\xi')$. This proves \eqref{eq:row-constants}.

  To verify the numerical inequalities, we use rational interval arithmetic.
  For $\nu\in[111/400,1/3]$, the addition formulas give
  \begin{equation}
    \label{eq:trig}
    \sin\delta(\nu)=\frac{\sqrt{3}(1-2\nu)-\sqrt{4\nu-1}}{4\nu}\quad\text{and}\quad
    \cos\delta(\nu)=\frac{1-2\nu+\sqrt{3}\sqrt{4\nu-1}}{4\nu}.
  \end{equation}
  For each nonnegative rational number $\chi$, let $m$ be the nonnegative
  integer such that
  \begin{displaymath}
    m^2\leq10^{28}\chi<(m+1)^2.
  \end{displaymath}
  Then $m/10^{14}\leq\sqrt{\chi}<(m+1)/10^{14}$. If $m^2=10^{28}\chi$,
  we use the exact value $m/10^{14}$. For an interval with nonnegative
  rational endpoints, monotonicity gives an enclosure for its square root
  from the lower bound at the left endpoint and the upper bound at the right.
  We substitute \eqref{eq:trig} in \eqref{eq:planar-components} and
  \eqref{eq:middle-constants} and use rational interval bounds throughout
  \eqref{eq:planar-components}--\eqref{eq:middle-G}.

  For example, in the first row $\upsilon_0=111/400$, $\psi_-=0$, and
  $\eta_+=\sqrt{31/100}/2$. We use \eqref{eq:trig} in \eqref{eq:planar-components}
  and evaluate \eqref{eq:vertex-bound} at the four pairs
  $(\omega,\xi)\in\{43/100,1\}\times\{0,1\}$. This gives $\max V\leq96632/10^5$.
  Substituting $\lambda=43/100$ and $\xi_+=1$ in \eqref{eq:middle-D} gives
  $\Delta_+/\Delta_-\leq96914/10^5$.

  Evaluating the formulas for the last three columns gives
  $\max V\leq99620/10^5<1$ in every row.
  In the rows giving a bound on $\Delta_+/\Delta_-$, we obtain
  $\Delta_+/\Delta_-\leq99924/10^5<1$. In the rows giving a bound on $1/G$,
  we obtain $1/G\leq99743/10^5<1$ and hence $G>1$.
\end{proof}

The supplementary programs \texttt{verify\_rational.py} and
\texttt{verify\_fixed\_point.py} verify the bounds in Table~\ref{tab:regular}
using rational interval arithmetic and integer fixed-point interval arithmetic,
respectively. Each program implements the scalar formulas and interval
operations separately. They use the same routines to read the table from the
TeX source and to check that its rows cover the stated parameter ranges.

\medskip

\FloatBarrier

\begingroup \raggedright

\endgroup

\end{document}